\documentclass[a4paper,12pt]{scrartcl}
\usepackage[english]{babel}

\usepackage{microtype}
\usepackage{fontspec}
\usepackage{amssymb}
\usepackage{mathtools}
\usepackage{tabularray}
\UseTblrLibrary{amsmath}
\UseTblrLibrary{booktabs}
\usepackage[amsmath,thmmarks,hyperref]{ntheorem}
\usepackage{csquotes}
\usepackage[shortlabels]{enumitem}
\usepackage{siunitx}

\makeatletter\newcommand\customitem[1]{\item[#1{\MakeLinkTarget[item]{}}]\def\@currentlabel{#1}}\makeatother

\usepackage[
	backend=biber,
	style=numeric,
	datamodel=reviewids,
	giveninits = true,
	sorting = ndt,
	maxnames = 8,
	sortlocale = en_US,
	doi=false
]{biblatex}

\DeclareFieldFormat{zblnumber}{%
  \textsc{Zbl}\addcolon\space
  \href{https://zbmath.org/#1}{\nolinkurl{#1}}%
}

\DeclareFieldFormat{jfmnumber}{%
  \textsc{JFM}\addcolon\space
  \href{https://zbmath.org/#1}{\nolinkurl{#1}}%
}

\DeclareFieldFormat{mrnumber}{%
  \textsc{MR}\addcolon\space
  \href{https://mathscinet.ams.org/mathscinet/article?mr=#1}{\nolinkurl{#1}}%
}

\newbibmacro*{mathlinks}{%
  \printfield{zblnumber}%
  \newunit\newblock
  \printfield{jfmnumber}%
  \newunit\newblock
  \printfield{mrnumber}%
}

\renewbibmacro*{doi+eprint+url}{%
  \iftoggle{bbx:doi}
    {\printfield{doi}}
    {}%
  \newunit\newblock
  \usebibmacro{mathlinks}%
  \newunit\newblock
  \iftoggle{bbx:eprint}
    {\usebibmacro{eprint}}
    {}%
  \newunit\newblock
  \iftoggle{bbx:url}
    {\usebibmacro{url+urldate}}
    {}%
}

\newbibmacro{string+doi}[1]{%
	 \iffieldundef{doi}{#1}{\href{https://doi.org/\thefield{doi}}{#1}}}
	 \DeclareFieldFormat{title}{\usebibmacro{string+doi}{\mkbibemph{#1}}}
	 \DeclareFieldFormat[article]{title}{\usebibmacro{string+doi}{\mkbibquote{#1}}}

\AtEveryBibitem{\clearfield{day}}

\usepackage{tikz}
\usetikzlibrary{arrows.meta,calc,positioning}

\usepackage{bm}

\addtokomafont{disposition}{\rmfamily}

\usepackage{hyperref}

\newcommand{\F}{\mathbb{F}}
\newcommand{\R}{\mathbb{R}}
\newcommand{\C}{\mathbb{C}}
\newcommand{\N}{\mathbb{N}}

\newcommand{\Q}{\mathbb{Q}}
\newcommand{\I}{\bm{i}}
\newcommand{\vek}[1]{\bm{#1}}

\newcommand{\qbinom}[3]{\genfrac{[}{]}{0pt}{}{#1}{#2}_{#3}}

\theorembodyfont{\upshape}
\theoremseparator{.}
\theoremsymbol{\ensuremath{\diamond}}
\newtheorem{theorem}{Theorem}
\newtheorem{corollary}[theorem]{Corollary}
\newtheorem{lemma}{Lemma}[section]
\newtheorem{fact}[lemma]{Fact}

\newtheorem{definition}[lemma]{Definition}

\newtheorem{remark}[lemma]{Remark}
\newtheorem{example}[lemma]{Example}

\theoremheaderfont{\itshape}
\theorembodyfont{\upshape}
\theoremstyle{nonumberplain}
\theoremseparator{.}
\theoremsymbol{\rule{1ex}{1ex}}
\newtheorem{proof}{Proof}

\numberwithin{table}{section}

\DeclareMathOperator{\OA}{OA}

\DeclareMathOperator{\im}{im}
\DeclareMathOperator{\rk}{rk}

\providecommand{\abs}[1]{\lvert#1\rvert}
\providecommand{\norm}[1]{\lVert#1\rVert}

\title{A characterization and an LP bound\\for designs in regular semilattices}
\author{%
	Michael Kiermaier%
	\thanks{
		University of Bayreuth, Institute for Mathematics, 95440 Bayreuth, Germany
		\newline
		email:~\texttt{michael.kiermaier@uni-bayreuth.de}
		\newline
		homepage:~\url{https://mathe2.uni-bayreuth.de/michaelk/}
	}
	\and
	Lukas Klawuhn%
	\thanks{
		Paderborn University, Department of Mathematics, 33098 Paderborn, Germany
		\newline
		email:~\texttt{klawuhn@math.upb.de}
	}
}

\begin{document}

\maketitle

\begin{abstract}
	We study designs in regular semilattices through their averaged intersection distribution.
	By a Cauchy--Schwarz argument, we obtain a system of inequalities such that equality at level $t$ is equivalent to the $t$-design property.
	It also leads to an entirely combinatorial linear programming bound on the size of a simple $t$-design, analogous to Delsarte's spectral bound.

	In the more restrictive Delsarte-regular setting, we identify the averaged intersection distribution as the $\nu$-transform of the inner distribution and relate the resulting $\nu$-distribution explicitly to Delsarte's dual distribution.
	This shows that Delsarte's LP bound is at least as strong as the new combinatorial bound.
	The latter can nevertheless yield non-elementary results and remains available for regular semilattices without an association scheme structure.
\end{abstract}

\section{Introduction}

\subsection{Background}
Codes and block designs have long been studied as combinatorial objects.
In his seminal 1973 work, Delsarte viewed block codes and combinatorial designs as subsets of the Hamming and Johnson association schemes, thereby placing them in a common framework and paving the way for far-reaching generalizations~\cite{Delsarte-1973-PhilRRSuppl10}.
While his description of codes through the inner distribution is very natural, his remarkable characterization of designs through the dual distribution---based on spectral properties of the ambient scheme and without a transparent combinatorial interpretation---appears almost as an algebraic miracle.
The nonnegativity properties of the dual distribution then gave rise to Delsarte's celebrated linear programming bounds on the sizes of codes and designs.

In~1976, Delsarte introduced a regular semilattice structure underlying certain association schemes, within which the combinatorial notion of a design extends naturally and coincides with his algebraic characterization, thus placing the classical theory in a substantially broader setting~\cite{Delsarte-1976-JCTSA20[2]:230-243}.
Still, the linear programming bound for designs in these \emph{Delsarte-regular} semilattices remained without a combinatorial explanation.

As demonstrated in~\cite{Suda-2012-DM312[10]:1827-1831, Kiermaier-Klawuhn-2026-arXiv:2608.14437}, the theory of designs remains meaningful for \emph{regular} semilattices, which form a broader class than Delsarte-regular semilattices and need not support an association scheme.
In this article, we investigate designs in regular semilattices, replacing Delsarte's dual distribution with the $\nu$-transform of the inner distribution.
The resulting \emph{$\nu$-distribution} is the averaged form of the block intersection distribution studied in~\cite{Kiermaier-Klawuhn-2026-arXiv:2608.14437} and hence entirely combinatorial in nature.

\subsection{New results and outline of the article}

Section~\ref{sec:poset_design} provides the preliminaries on regular posets and designs on their top level $\Omega$.
We work in the general setting of complex-valued weighted designs, that is, functions $\Omega\to\C$.

Section~\ref{sec:design_characterization} studies the averaged intersection distribution of designs.
An application of the Cauchy--Schwarz inequality yields a system of inequalities for this distribution related to the Mendelsohn equations (Theorem~\ref{thm:general:design_characterize_mendelsohn}).
Remarkably, the $t$-design property is characterized by equality in the single inequality indexed by $t$, whereas Delsarte's characterization requires equality in the first $t$ nontrivial dual-distribution inequalities.
Our result generalizes the corresponding characterizaton for classical combinatorial designs by Hobart~\cite[Th.~1]{Hobart-1989-EuJC10[5]:445-448} to weighted functions in regular semilattices.

In Section~\ref{sec:bound}, these conditions yield, in parallel with Delsarte's use of the nonnegativity inequalities for the dual distribution, a linear programming bound on the size of a simple $t$-design (Theorem~\ref{thm:general:LP_design}).
We henceforth call this bound the \emph{combinatorial LP bound}.
Notably, it holds under the weaker assumptions of Section~\ref{sec:poset_design} and therefore applies even in the absence of an association scheme structure.
Theorem~\ref{thm:lp_trivial_char} characterizes the cases in which the LP bound is trivial, i.\,e., yields only the trivial bound $\lambda \geq 1$.
The cases $t=1$ and, for short semilattices, $t=2$ are then treated explicitly in Corollary~\ref{cor:lp_t=1} and Corollary~\ref{cor:lp_t=2}, respectively.

From Section~\ref{sec:delsarte} on, we impose an additional regularity assumption, thereby passing to the setting of Delsarte-regular semilattices from \cite{Delsarte-1976-JCTSA20[2]:230-243}, where $\Omega$ carries an association scheme.
Following Delsarte's article, we recall the necessary foundations of his theory.

Section~\ref{sec:distributions} identifies the averaged intersection distribution as the $\nu$-transform of the inner distribution.
Its condensed form is naturally associated with the \emph{Gram basis}, the third distinguished basis of the Bose--Mesner algebra of an association scheme $\mathcal R$ on a Delsarte-regular semilattice and a bridge between the combinatorial and spectral descriptions of $\mathcal R$.
The characterization from Theorem~\ref{thm:general:design_characterize_mendelsohn} is then reformulated as a system of equalities and inequalities for the $\nu$-distribution (Theorem~\ref{thm:nu_dist_eq_ineq}) and compared with the classical conditions on the dual distribution.

In Delsarte-regular semilattices, both the combinatorial and Delsarte's LP bounds are available.
Section~\ref{sec:compare} establishes their precise relationship through Theorem~\ref{thm:gram_vs_dual}.
Delsarte's LP bound implies the combinatorial LP bound and may therefore be stronger.
The combinatorial bound, however, requires weaker assumptions, has a purely combinatorial and structurally simpler derivation, and can be computed without knowledge of the eigenvalues of an association scheme.
The section concludes with three examples illustrating the range of possible outcomes.

\section{Designs in regular posets}\label{sec:poset_design}
Our objective is to study designs in regular semilattices, as introduced by Delsarte in~\cite{Delsarte-1976-JCTSA20[2]:230-243}.
The precise setting follows \cite{Kiermaier-Klawuhn-2026-arXiv:2608.14437} and is slightly more general than Delsarte's.
It includes classical designs, subspace designs, and orthogonal arrays as designs in the Johnson, the $q$-Johnson, and the Hamming semilattice, respectively.
For textbooks and surveys on these long-established combinatorial objects, see \cite{Beth-Jungnickel-Lenz-1999-DesignTheoryI, Beth-Jungnickel-Lenz-1999-DesignTheoryII}, \cite{Braun-Kiermaier-Wassermann-2018-SignalsCommunTechnol:171-211}, and~\cite{Hedayat-Sloane-Stufken-1999-OrthogonalArrays}.

Let $(X,{\leq})$ be a finite poset with bottom element $\bot$.
As usual, the \emph{length} $\ell(a,b)$ of elements $a,b\in X$ with $a \leq b$ is defined as the length $r$ of the longest chain $a = x_0 < \ldots < x_r = b$ from $a$ to $b$.
Moreover, the \emph{height} of an element $a\in X$ is $h(a) = \ell(\bot,a)$.
We extend the notion of the height to nonempty subsets $A \subseteq X$ via $h(A) = \max_{x\in A} h(x)$.

The height function partitions $X$ into the \emph{levels}
\[
	X_r = h^{-1}(\{r\}) = \{x\in X \mid h(x) = r\}
\]
where $r\in\{0,\ldots,m\}$ and $m = h(X)$ denotes the largest height in $X$.
Clearly, $X_0 = \{\bot\}$, and each level $X_r$ is an antichain.
In what follows, the top level $\Omega = X_m$ will play a special role.

\begin{definition}
	Let $(X,{\leq})$ be a finite poset with bottom element $\bot$.
	We define the following regularity properties.
	\begin{enumerate}[(a)]
		\customitem{(R$\theta$)}\label{regular:theta}
		For all $r\in\{0,\ldots,m\}$, the number
		\[
			\theta(r) = \#\{x\in \Omega \mid a \leq x\}
		\]
		is constant over all choices of $a\in X_r$.
		\customitem{(R$\mu$)}\label{regular:mu}
		For all $r,s\in\{0,\ldots,m\}$, the number
		\[
			\mu(r,s) = \#\{x\in X_s \mid a \leq x \leq b\}
		\]
		is constant over all choices of $(a,b)\in X_r \times \Omega$ with $a \leq b$.%
		\footnote{
			The number $\mu(r,s)$ is well-defined: For each $r$, at least one pair $(a,b) \in X_r \times \Omega$ with $a \leq b$ exists.
		}
		\customitem{(R$\nu$)}\label{regular:nu}
		For all $r,s\in\{0,\ldots,m\}$, the number
		\[
			\nu(r,s) = \#\{x\in X_r \mid x \leq a\}
		\]
		is constant over all choices of $a\in X_s$.
	\end{enumerate}
	A finite poset will be called \emph{regular} if it has a bottom element and satisfies all the regularity properties~\ref{regular:theta},~\ref{regular:mu}, and~\ref{regular:nu}.

	The symbols $\theta$, $\mu$, and $\nu$ are adopted from~\cite{Delsarte-1976-JCTSA20[2]:230-243}.
	As a mnemonic, we suggest \emph{\textbf{t}op} for $\theta$ (counting upward), \emph{\textbf{m}iddle} for $\mu$ (counting in between), and \emph{\textbf{n}adir} or \emph{\textbf{n}ether} for $\nu$ (counting downward).
\end{definition}

In the following, we collect a few elementary properties of finite regular posets; for details, see \cite{Kiermaier-Klawuhn-2026-arXiv:2608.14437}.
As observed in \cite[Lem.~2.1]{Suda-2012-DM312[10]:1827-1831}, the regularity property $\theta$ can be extended to arbitrary top levels:
For all $r,s\in\{0,\ldots,m\}$ and all $a\in X_r$, we have
\[
	\theta(r,s) = \frac{\theta(r)}{\theta(s)} \mu(r,s) = \#\{x\in X_s \mid a \leq x\}\text{.}
\]
The previous one-variable definition of $\theta$ is recovered as $\theta(r) = \theta(r,m)$.

Interpreted as the $(r,s)$-entry of a matrix, the regularity parameters $\theta(r,s)$, $\mu(r,s)$, and $\nu(r,s)$ define the $((m+1)\times (m+1))$-matrices $(\theta)$, $(\mu)$, and $(\nu)$.
All these matrices are upper unitriangular integer matrices and, hence, invertible with upper unitriangular integral inverses.
Their entries will be denoted by $\theta'(r,s)$, $\mu'(r,s)$, and $\nu'(r,s)$.
Moreover, the matrices $(\theta)$ and $(\nu)$, and for graded regular posets also $(\mu)$, are strictly positive above the diagonal.
For all $r\in\{0,\ldots,m\}$, we have $\mu(r,m) = \nu(0,r) = 1$ and $\mu(0,r) = \nu(r,m)$, and for the level sizes we have
\begin{equation}\label{eq:size_X_i}
	\#X_0 = 1\text{,}\qquad
	\#X_r = \theta(0,r) = \frac{\theta(0)}{\theta(r)} \mu(0,r) = \frac{\theta(0)}{\theta(r)} \nu(r,m)
	\text{,}\qquad\text{and}\qquad
	\#\Omega = \theta(0)\text{.}
\end{equation}

\begin{lemma}[$\nu$-inversion]\label{lem:nu_inversion}
	Let $r\in\{0,\ldots,m\}$ and $\vek{v}, \vek{w} \in \C^{r+1}$.
	Then
	\[
                \forall i\in\{0,\ldots,r\} : \sum_{j=i}^r\nu(i,j) v_j = w_i
                \iff
                \forall j\in\{0,\ldots,r\} : \sum_{i=j}^r\nu'(j,i) w_i = v_j\text{.}
        \]
\end{lemma}

\begin{proof}
	Let $A$ be the top left $(r+1)\times (r+1)$ submatrix of $(\nu)$.
	By the triangular form of $(\nu)$, the matrix $A$ is invertible, and its inverse $A^{-1}$ is the top left $(r+1)\times (r+1)$ submatrix of $(\nu')$.
	Now the statement reduces to $A \vek{v} = \vek{w} \iff \vek{v} = A^{-1} \vek{w}$.
\end{proof}

\begin{example}\label{ex:l_cycle}
	We consider the following poset derived from an $\ell$-cycle with $\ell \geq 3$:
	Let $X = X_0 \cup X_1 \cup X_2$ with
	\[
		X_0 = \{\emptyset\}\text{,}\quad
		X_1 = \binom{\{1,\ldots,\ell\}}{1}\text{,}\quad
		X_2 = \{\{1,2\}, \{2,3\}, \ldots, \{\ell-1,\ell\}, \{\ell,1\}\}\text{.}
	\]
	One checks that $(X,{\subseteq})$ is a $\cap$-semilattice with bottom element $\emptyset$, cardinality as height function (such that the given sets $X_0, X_1, X_2$ are indeed the levels), and regularity properties~\ref{regular:theta}, \ref{regular:mu}, and \ref{regular:nu}, where the numbers $\theta$, $\mu$ and $\nu$ are given by the matrices
	\[
		(\theta) =
		\begin{pmatrix}
			1 & \ell & \ell\\
			  & 1 & 2\\
			  &   & 1
		\end{pmatrix}\text{,}
		\qquad
		(\nu) =
		\begin{pmatrix}
			1 & 1 & 1\\
			  & 1 & 2\\
			  &   & 1
		\end{pmatrix}\text{,}
		\qquad
		(\mu) =
		\begin{pmatrix}
			1 & 2 & 1\\
			  & 1 & 1\\
			  &   & 1
		\end{pmatrix}\text{.}
	\]
	Together, $(X,{\subseteq})$ is regular.
\end{example}

We will develop the theory of designs for general complex-valued functions $\beta:\Omega\to\mathbb{C}$, which can be understood as attaching weights to the elements of $\Omega$.
The classical \emph{set case}, where one works with a subset $A\subseteq \Omega$ rather than a weight function, is included as the special case $\beta=\chi_A$, where $\chi_A : \Omega \to\{0,1\}$ denotes the characteristic function of $A$.
In the following, $\C^{\Omega}$ is equipped with the standard Hermitian inner product $(\beta, \gamma) \mapsto \langle \beta, \gamma\rangle = \beta^{\ast} \gamma$, where $\beta^{\ast}$ is the conjugate transpose of $\beta$.
As usual, we write $\norm{\beta} = \sqrt{\beta^{\ast} \beta}$, and we use the abbreviation
\[
	\#\beta = \sum_{x\in \Omega} \beta(x) = \vek{1}_{\Omega}^{\ast} \beta = \overline{\beta^{\ast} \vek{1}_{\Omega}}\text{,}
\]
with the idea that in the set case $A \subseteq \Omega$, the size of $A$ equals $\#\chi_A$.

\begin{definition}\label{def:poset_design}
	Let $\beta \in \C^\Omega$.
	For $t\in \{0,\ldots,m\}$ and $a\in X_t$, we define
	\[
		\lambda^{(\beta)}(a) = \sum_{\substack{x\in \Omega \\ a \leq x}} \beta(x)\text{.}
	\]

	If $\lambda = \lambda^{(\beta)}(a)$ is constant over all choices of $a\in X_t$, the function $\beta$ is called a \emph{design} of \emph{strength} $t$ or, in short, a \emph{$t$-design}.
	The parameter $\lambda$ is called the \emph{index} of the $t$-design $\beta$.

	A subset $D\subseteq \Omega$ is identified with its characteristic function $\chi_D$.
	Accordingly, $D$ is a \emph{$t$-design} (of \emph{index} $\lambda$) if $\chi_D$ is a $t$-design (of index $\lambda$) in the above sense.
	In the case $\lambda = 1$, $D$ is called a \emph{Steiner system}.
\end{definition}

\begin{example}[Trivial designs]
	For every $t\in\{0,\ldots,m\}$, there are the following two \emph{trivial} designs:
	The \emph{empty design} $D = \emptyset$ is a $t$-design of index $\lambda = 0$, and the \emph{complete design} $D = \Omega$ is a $t$-design of index $\lambda = \theta(t)$.
	The index of the complete design is often denoted by $\lambda_{\max} = \theta(t)$ in the literature, since in the set case, it is the maximum possible index of a $t$-design.
\end{example}

An elementary counting argument shows that, for every $s\in\{0,\ldots,t\}$, each $t$-design of index $\lambda$ is also an $s$-design with the \emph{reduced} parameters $s$-$(v,k,\lambda_s)$, where
\[
	\lambda_s = \lambda \frac{\theta(s)}{\theta(t)}\text{,}
\]
see~\cite[Prop.~2.4]{Suda-2012-DM312[10]:1827-1831}.
In particular,
\[
	\#\beta = \lambda_0 = \lambda \frac{\theta(0)}{\theta(t)}\text{.}
\]

For an integer-valued design $\beta$, all the values $\lambda_s$ are integers, implying the \emph{divisibility conditions} $\theta(t) \mid \lambda \theta(s)$ for all $s\in\{0,\ldots,t\}$.
Equivalently
\[
	\frac{\theta(t)}{\gcd(\theta(0),\ldots,\theta(t))} \mid \lambda\text{,}
\]
see~\cite[Th.~1]{Kiermaier-Klawuhn-2026-arXiv:2608.14437}.

\begin{example}\label{ex:cycle_t1}
	We consider strength~$1$ in the $\ell$-cycle poset from Example~\ref{ex:l_cycle} in the set case:
	Let $D \subseteq \Omega$ be a nonempty $1$-design of index $\lambda$.
	The complete $1$-design has index $\lambda_{\max} = \theta(1) = 2$, so $\lambda\in\{1,2\}$, and in the case $\lambda = 2$, $D$ is the complete design.

	By $\theta(0) = \ell$ and $\theta(1) = 2$, we have $\lambda_0 = \lambda\, \frac{\ell}{2}$.
	This gives the divisibility condition
	\[
		2 \mid \ell\lambda\text{,}
	\]
	ruling out index $1$ for odd $\ell$.
	For even $\ell$, this is no restriction on $\lambda$, and the $1$-design
	\[
		D = \{\{1,2\},\{3,4\},\ldots,\{\ell-1,\ell\}\}
	\]
	shows that index $1$ can indeed be realized.
\end{example}

\begin{definition}
	For $r,s\in\{0,\ldots,m\}$ with $r \leq s$, we define the \emph{$r$-vs-$s$ inclusion matrix} $W_{rs} \in \C^{X_r \times X_s}$ by%
	\footnote{
		In Delsarte's notation in~\cite{Delsarte-1976-JCTSA20[2]:230-243}, these matrices are denoted by $A_{rs}$ and called \emph{Riemann matrices}.
		The choice of the letter $W$ follows the common notation in design theory.
	}
	\[
		(W_{rs})_{xy} =
		\begin{cases}
			1 & \text{if $x\leq y$,}\\
			0 & \text{otherwise.}
		\end{cases}
	\]
\end{definition}

\begin{lemma}\label{lem:general:W_design_characterization}
	Let $\beta\in\C^\Omega$ and $t\in\{0,\ldots,m\}$.
	Then $\beta$ is a $t$-design of index $\lambda$ if and only if
	\[
		W_{tm} \beta = \lambda \vek{1}_{X_t}\text{.}
	\]
\end{lemma}

\begin{proof}
	This is immediate from the definitions.
\end{proof}

\begin{lemma}\label{lem:W_row_column_sum}
	Let $r,s\in\{0,\ldots,m\}$ with $r\leq s$.
	All column sums of $W_{rs}$ equal $\nu(r,s)$, and all row sums of $W_{rs}$ equal $\theta(r,s)$.
	In other words,
	\[
		\vek{1}_{X_r}^{\ast} W_{rs} = \nu(r,s) \vek{1}^{\ast}_{X_s}
		\qquad\text{and}\qquad
		W_{rs} \vek{1}_{X_s} = \theta(r,s) \vek{1}_{X_r}\text{.}
	\]
\end{lemma}

\begin{proof}
	For $b\in X_s$, the sum of the $b$-th column of $W_{rs}$ equals the number of $x\in X_r$ with $x\leq b$, which is $\nu(r,s)$.
	For $a\in X_r$, the sum of the $a$-th row of $W_{rs}$ equals the number of $y\in X_s$ with $a \leq y$, which is $\theta(r,s)$.
\end{proof}

From now on, we assume that the regular poset $(X,{\leq})$ additionally carries the structure of a $\wedge$-semilattice, that is, any two elements $x,y\in X$ have a unique infimum $x \wedge y \in X$.
A particularly important class is formed by the short finite regular $\wedge$-semilattices:
a finite $\wedge$-semilattice with bottom element $\bot$ is called \emph{short} if every element is the meet of two top-level elements, i.\,e., if $\Omega \wedge \Omega = X$.
Short regular semilattices satisfy certain additional properties, including $\theta(0) > \theta(1) > \ldots > \theta(m) = 1$.%
\footnote{
	For general regular semilattices, we only have $\theta(0) \geq \theta(1) \geq \ldots \geq \theta(m) = 1$.
}

\begin{definition}
	For $r\in\{0,\ldots,m\}$, the \emph{intersection numbers} of $\beta\in \C^{\Omega}$ with respect to $a\in X$ are defined as
	\[
		\alpha_r(a) = \sum_{\substack{y\in \Omega \\ h(y \wedge a) = r}} \beta(y)\text{.}
	\]
\end{definition}

\begin{fact}[{{Mendelsohn equations~\cite{Kiermaier-Klawuhn-2026-arXiv:2608.14437}}}]\label{fct:general:mendelsohn}
	Let $\beta\in \C^{\Omega}$ be a $t$-design, and let $a\in X$.
	Then the following systems of equations hold, and they are equivalent.
	\begin{enumerate}[(a)]
		\item\label{fct:general:mendelsohn:mendelsohn}\emph{Mendelsohn equations.}\nobreak\hspace{1em}\ignorespaces
		For all $r\in\{0,\ldots,t\}$,
		\[
			\sum_{s=r}^m \nu(r,s) \alpha_s(a) = \nu(r,h(a)) \lambda_r\text{.}
		\]
		The right-hand side admits the alternative expressions
		\[
			\nu(r,h(a)) \lambda_r
			= \nu(r,h(a)) \frac{\theta(r)}{\theta(t)} \lambda
			= \nu(r,h(a)) \frac{\theta(r)}{\theta(0)} \#\beta\text{.}
		\]
		\item\label{fct:general:mendelsohn:koehler}\emph{Köhler parametrization.}\nobreak\hspace{1em}\ignorespaces
		For all $r\in\{0,\ldots,t\}$,
		\[
			\alpha_r(a)
			= \sum_{s=r}^t \nu'(r,s)\nu(s,h(a)) \lambda_s - \sum_{u=t+1}^m \Big(\sum_{s=r}^t \nu'(r,s)\nu(s,u)\Big)\alpha_u(a)\text{,}
		\]
		where the inner sum on the right-hand side admits the alternative form
		\[
			\sum_{s=r}^t \nu'(r,s)\nu(s,u) = -\sum_{s=t+1}^u \nu'(r,s)\nu(s,u)\text{.}
		\]
	\end{enumerate}
\end{fact}

For more on intersection numbers in the Johnson and $q$-Johnson semilattices, see~\cite{Kiermaier-Pavcevic-2015-JCD23[11]:463-480}.
We conclude this section by discussing four fundamental families of regular semilattices, all of which are also included in~\cite{Delsarte-1976-JCTSA20[2]:230-243}.

\begin{example}[Johnson and $q$-Johnson semilattice]
	Let $V$ be a finite set of size $v$, and fix an integer $m\in\{0,\ldots,v\}$.
	The \emph{Johnson semilattice} $J(v,m)$ consists of the set $X$ of all subsets of $V$ of size at most $m$, ordered by set inclusion.
	In other words, it is the subset lattice of $V$, truncated at cardinality $m$.
	For $A\in X$, we have $h(A) = \#A$, and the semilattice has height $m$.

	In the corresponding $q$-analog setting, let $V$ be an $\F_q$-vector space of finite dimension $v$, and fix an integer $m\in \{0,\ldots,v\}$.
	The \emph{$q$-Johnson semilattice} $J_q(v,m)$ consists of the set $X$ of all subspaces of $V$ of dimension at most $m$, ordered by inclusion.
	In other words, it is the subspace lattice of $V$, truncated at dimension $m$.
	For $A\in X$, we have $h(A) = \dim(A)$, and the semilattice again has height $m$.

	With the ordinary case interpreted as $q=1$, the regularity parameters of the semilattices $J(v,m)$ and $J_q(v,m)$ are
	\begin{align*}
		\theta(r,s) & = \qbinom{v-r}{s-r}{q}\text{,} &
		\mu(r,s) & = \qbinom{m-r}{s-r}{q}\text{,} &
		\nu(r,s) & = \qbinom{s}{r}{q}\text{.}
	\end{align*}
	The Johnson and $q$-Johnson semilattices are short if and only if $m \leq \frac{v}{2}$.

	Designs in the Johnson schemes are precisely the classical combinatorial designs, while designs in the $q$-Johnson schemes are subspace designs.
\end{example}

\begin{example}[Hamming and $q$-Hamming semilattice]
	Let $M$ and $V$ be finite sets of sizes $m$ and $v \geq 1$, respectively.
	The \emph{Hamming semilattice} $H(m,v)$ is the poset of all partial maps $M \to V$.
	More explicitly, $X$ consists of all maps $f : W_f \to V$ with $W_f \subseteq M$, and for $f,g\in X$ we have $f \leq g$ if and only if $W_f \subseteq W_g$ and $g|_{W_f} = f$.
	The height function of this semilattice is $h(f) = \#W_f$, and the semilattice has height $m$.
	Moreover, the meet $f \wedge g$ has domain
	\[
		W_{f\wedge g} = \{x\in W_f \cap W_g \mid f(x) = g(x)\}
	\]
	and is given by
	\[
		(f\wedge g)(x) = f(x) = g(x)\text{.}
	\]
	Equivalently, one may adjoin a new symbol $\ast$ to $V$, with the meaning \enquote{not defined}, and identify the elements $f\in X$ with maps $M \to V \cup \{{\ast}\}$ by setting $f(x) = {\ast}$ for all $x\in M \setminus W_f$.%
	\footnote{
		We prefer the description in terms of variable domains $W_f$, since it is more natural for forming the $q$-analog.
	}

	The top level $\Omega$ consists of all maps $f : M \to V$.
	It can be identified with the usual Hamming space in coding theory as follows:
	the set $V$ is regarded as an alphabet and $M$ as the set of positions, typically $M = \{1,\ldots,m\}$, so that maps $M \to V$ are the same as words in $V^m$.
	Moreover, the words corresponding to two maps $f, g : M \to V$ are at Hamming distance $d$ if and only if $h(f \wedge g) = m-d$.

	In the corresponding $q$-analog setting, let $M$ and $V$ be finite $\F_q$-vector spaces of dimensions $m$ and $v$, respectively.
	The \emph{$q$-Hamming semilattice} $H_q(m,v)$ is the poset of all partial linear maps $M \to V$.
	More explicitly, $X$ consists of all linear maps $f : W_f \to V$ with a subspace $W_f \subseteq M$, with the order and meet as above.
	The height function of this semilattice is $h(f) = \dim(W_f)$, and the semilattice again has height $m$.
	The top level $\Omega$ consists of all linear maps $f : M \to V$.
	This corresponds to the metric space underlying $q$-ary $v\times m$ rank-metric codes:
	after fixing bases of $M$ and $V$, $\Omega$ can be identified with the set of all $v \times m$ matrices over $\F_q$.
	Furthermore, the matrices corresponding to two linear maps $f, g : M \to V$ are at rank distance $d$, i.\,e., $\rk(f - g) = d$, if and only if $h(f \wedge g) = m-d$.%
	\footnote{This follows from $W_{f\wedge g} = \ker(f-g)$ and the rank-nullity theorem.}

	With the ordinary case interpreted as $q=1$, the regularity parameters of the semilattices $H(m,v)$ and $H_q(m,v)$ are
	\begin{align*}
		\theta(r,s) & = (\#V)^{s-r}\qbinom{m-r}{s-r}{q}\text{,} &
		\mu(r,s) & = \qbinom{m-r}{s-r}{q}\text{,} &
		\nu(r,s) & = \qbinom{s}{r}{q}\text{.}
	\end{align*}
	For the ordinary Hamming semilattice with $m > 0$, the requirement $v \geq 1$ is necessary for the intended maximum height to be $m$.%
	\footnote{
		If $v=0$ and $m > 0$, there are no total maps $M \to V$.
	}
	The Hamming semilattice is short precisely for $v \geq 2$, together with the exceptional case $(m,v) = (0,1)$.
	The $q$-Hamming semilattice is short if and only if $v \geq m$.

	Designs in the Hamming schemes are orthogonal arrays, and those of index $\lambda=1$ correspond to MDS codes.
	Designs in the $q$-Hamming schemes are mostly studied in the index-$1$ case, which corresponds to MRD codes.
\end{example}

\section{A characterization of designs}\label{sec:design_characterization}
As in Section~\ref{sec:poset_design}, $(X,{\leq})$ is a finite regular $\wedge$-semilattice.
We retain all notation introduced in the previous section.

\begin{definition}
	For $r\in\{0,\ldots,m\}$, let $\Delta_r$ be the $\Omega\times\Omega$ matrix defined by%
	\footnote{The symbol $\delta$ denotes the Kronecker delta.}
	\[
		(\Delta_r)_{xy}
		= \delta_{r, h(x\wedge y)}
		= \begin{cases}
			1 & \text{if }x \wedge y \in X_r\text{,} \\
			0 & \text{otherwise.}
		\end{cases}
	\]
	The \emph{averaged intersection distribution} $(\bar{\alpha}_0,\ldots,\bar{\alpha}_m)$ of a function $\beta\in\C^\Omega\setminus\{\vek{0}\}$ is defined as
	\[
		\bar{\alpha}_r
		= \frac{1}{\norm{\beta}^2}\sum_{x\in\Omega}\overline{\beta(x)} \alpha_r(x)
		= \frac{1}{\norm{\beta}^2}\sum_{\substack{x,y \in \Omega \\ h(x \wedge y) = r}} \overline{\beta(x)} \beta(y)
		= \frac{\beta^{\ast} \Delta_r \beta}{\norm{\beta}^2} \text{.}
	\]
	We denote the occurring meet heights, i.\,e., the values of the form $h(x \wedge y)$ with $x,y\in\Omega$ by $m = e_0 > e_1 > \ldots > e_n$.%
	\footnote{
		The descending order of the values $e_i$ anticipates the next section, where the top level $\Omega$ carries the structure of an association scheme.
		In key examples, this scheme is metric, and the chosen order is the one compatible with the induced distance.
	}
	In particular, $n+1$ is the number of distinct meet heights.
	Clearly, $n \leq m$, and the finite regular $\wedge$-semilattice $(X,{\leq})$ is short if and only if $n = m$.
\end{definition}

\begin{lemma}\label{lem:gen:alpha_bar_basics}
	Let $\beta\in\C^{\Omega} \setminus\{\vek{0}\}$ and $(\bar{\alpha}_0,\ldots,\bar{\alpha}_m)$ its averaged intersection distribution.
	\begin{enumerate}[(a)]
		\item\label{lem:gen:alpha_bar_basics:real} $\bar{\alpha}_r \in \R$ for all $r\in\{0,\ldots,m\}$.
		\item\label{lem:gen:alpha_bar_basics:0} $\bar{\alpha}_r = 0$ for all $r\in\{0,\ldots,m\} \setminus \{e_0,\ldots,e_n\}$.
		\item\label{lem:gen:alpha_bar_basics:m} $\bar{\alpha}_m = 1$.
		\item\label{lem:gen:alpha_bar_basics:sum} $\bar{\alpha}_0 + \ldots + \bar{\alpha}_m = \frac{\abs{\#\beta}^2}{\norm{\beta}^2}$.
	\end{enumerate}
\end{lemma}

\begin{proof}
	Part~\ref{lem:gen:alpha_bar_basics:real}:
	With $\Delta_r^{\ast} = \Delta_r$, we have
	\[
		\overline{\bar{\alpha}_r}
		= \frac{1}{\norm{\beta}^2} (\beta^{\ast} \Delta_r \beta)^{\ast}
		= \frac{1}{\norm{\beta}^2} \beta^{\ast} \Delta_r^{\ast} \beta
		= \bar{\alpha}_r\text{.}
	\]
	Part~\ref{lem:gen:alpha_bar_basics:0} is immediate from the definition of the heights $e_i$.

	Part~\ref{lem:gen:alpha_bar_basics:m}:
	Since $\Delta_m$ is the identity matrix,
	\[
		\bar{\alpha}_m = \frac{\beta^{\ast} \Delta_m \beta}{\norm{\beta}^2} = \frac{\norm{\beta}^2}{\norm{\beta}^2} = 1\text{.}
	\]

	Part~\ref{lem:gen:alpha_bar_basics:sum}:
	Since $\Delta_0 + \ldots + \Delta_m = \vek{1}_{\Omega} \vek{1}_{\Omega}^{\ast}$ is the all-ones matrix,
	\[
		\sum_{r = 0}^m \bar{\alpha}_r
		= \frac{1}{\norm{\beta}^2} \beta^{\ast} \Big(\sum_{r=0}^m \Delta_r\Big) \beta
		= \frac{1}{\norm{\beta}^2} (\beta^{\ast} \vek{1}_{\Omega})(\vek{1}_{\Omega}^{\ast} \beta)
		= \frac{\overline{\#\beta} \cdot \#\beta}{\norm{\beta}^2}
		= \frac{\abs{\#\beta}^2}{\norm{\beta}^2}\text{.}
	\]
\end{proof}

Theorem~\ref{fct:general:mendelsohn} yields the following equation systems for the averaged intersection distribution of a design.

\begin{corollary}\label{cor:general_average_mendelsohn}
	Let $\beta\in\C^{\Omega} \setminus\{\vek{0}\}$ be a $t$-design and $(\bar{\alpha}_0,\ldots,\bar{\alpha}_m)$ its averaged intersection distribution.
	Then the following systems of equations hold, and they are equivalent.
	\begin{enumerate}[(a)]
		\item\label{cor:general_average_mendelsohn:mendelsohn}
			For all $r\in\{0,\ldots,t\}$,
			\[
				\sum_{s=r}^m \nu(r,s) \bar{\alpha}_s = \nu(r,m) \frac{\theta(r)}{\theta(0)} \, \frac{\abs{\#\beta}^2}{\norm{\beta}^2}\text{.}
			\]
		\item\label{cor:general_average_mendelsohn:koehler}
			For all $r\in\{0,\ldots,t\}$,
			\[
				\bar\alpha_r = \sum_{s=r}^t \nu'(r,s)\nu(s,m)\frac{\theta(s)}{\theta(0)} \frac{\abs{\#\beta}^2}{\norm{\beta}^2} - \sum_{s=t+1}^m \Big(\sum_{u=r}^t \nu'(r,u)\nu(u,s)\Big)\bar\alpha_s\text{.}
			\]
		\end{enumerate}
\end{corollary}

\begin{proof}
	Part~\ref{cor:general_average_mendelsohn:mendelsohn}:
	For all $r\in\{0,\ldots,t\}$,
	\begin{align*}
		\norm{\beta}^2 \sum_{s=r}^m \nu(r, s) \bar{\alpha}_s
		& = \sum_{s=r}^m \nu(r,s) \sum_{x\in \Omega} \overline{\beta(x)} \alpha_s(x) \\
		& = \sum_{x\in \Omega} \overline{\beta(x)} \sum_{s=r}^m \nu(r,s) \alpha_s(x)
		\overset{\text{Th.~\ref{fct:general:mendelsohn}\ref{fct:general:mendelsohn:mendelsohn}}}{=} \sum_{x\in \Omega} \overline{\beta(x)} \nu(r,m) \frac{\theta(r)}{\theta(0)} \#\beta \\
		& = \nu(r,m) \frac{\theta(r)}{\theta(0)} \#\beta \overline{\sum_{x\in \Omega} \beta(x)}
		= \nu(r,m) \frac{\theta(r)}{\theta(0)} \abs{\#\beta}^2\text{.}
	\end{align*}
	Part~\ref{cor:general_average_mendelsohn:koehler} is equivalent to Part~\ref{cor:general_average_mendelsohn:mendelsohn} by the same $\nu$-inversion argument as in the proof of Theorem~\ref{fct:general:mendelsohn}\ref{fct:general:mendelsohn:koehler}.
\end{proof}

The following is essentially \cite[Lem.~6]{Delsarte-1976-JCTSA20[2]:230-243}.

\begin{lemma}\label{lem:general:W_to_Delta}
	For all $r\in\{0,\ldots,m\}$, we have
	\[
		W_{rm}^{\ast} W_{rm} = \sum_{s=r}^m \nu(r,s) \Delta_s\text{.}
	\]
\end{lemma}

\begin{proof}
	For all $(a,b)\in \Omega\times \Omega$, we have
	\begin{align*}
		(W_{rm}^{\ast} W_{rm})_{ab}
		= \sum_{x\in X_r} (W_{rm})_{xa} (W_{rm})_{xb}
		& = \#\{x\in X_r \mid x \leq a \text{ and }x \leq b\} \\
		& = \#\{x\in X_r \mid x \leq a \wedge b\}
		= \nu(r,h(a\wedge b))
	\end{align*}
	and
	\[
		\Big(\sum_{s=r}^m \nu(r,s) \Delta_s\Big)_{ab}
		= \sum_{s=0}^m \nu(r,s) \delta_{s, h(a\wedge b)}
		= \nu(r,h(a\wedge b))\text{.}
	\]
\end{proof}

\begin{lemma}\label{lem:W_beta_scalar_prods}
	Let $\beta\in\C^{\Omega}\setminus\{\vek{0}\}$ and $(\bar{\alpha}_0,\ldots,\bar{\alpha}_m)$ be the averaged intersection distribution of $\beta$.
	Then for all $t\in\{0,\ldots,m\}$,
	\[
		\langle \vek{1}_{X_t}, W_{tm} \beta \rangle = \nu(t,m) \#\beta
		\qquad\text{and}\qquad
		\norm{W_{tm}\beta}^2 = \norm{\beta}^2 \sum_{s=t}^m \nu(t,s) \bar{\alpha}_s\text{.}
	\]
\end{lemma}

\begin{proof}
	We have
	\[
		\langle \vek{1}_{X_t}, W_{tm} \beta \rangle
		= \vek{1}_{X_t}^{\ast} W_{tm} \beta
		\overset{\text{Lem.~\ref{lem:W_row_column_sum}}}{=} \nu(t,m) \vek{1}_{\Omega}^{\ast} \beta
		= \nu(t,m) \#\beta
	\]
	and
	\begin{multline*}
		\norm{W_{tm}\beta}^2
		= \beta^{\ast} W_{tm}^{\ast} W_{tm} \beta
		\overset{\text{Lem.~\ref{lem:general:W_to_Delta}}}{=} \beta^{\ast} \Big(\sum_{s=0}^m \nu(t,s) \Delta_s\Big) \beta \\
		= \sum_{s=t}^m \nu(t,s) \beta^{\ast} \Delta_s \beta
		= \norm{\beta}^2 \sum_{s=t}^m \nu(t,s) \bar{\alpha}_s\text{.}
	\end{multline*}
\end{proof}

The following theorem generalizes Corollary~\ref{cor:general_average_mendelsohn}\ref{cor:general_average_mendelsohn:mendelsohn} to a system of inequalities.
Moreover, it characterizes the property of being a $t$-design by a \emph{single} equation on the averaged intersection distribution.

\begin{theorem}\label{thm:general:design_characterize_mendelsohn}
	Let $\beta\in\C^{\Omega}\setminus\{\vek{0}\}$ and let $(\bar{\alpha}_0,\ldots,\bar{\alpha}_m)$ be the averaged intersection distribution of $\beta$.
	Then for all $r\in\{0,\ldots,m\}$,
	\begin{equation}\label{eq:general:mendelsohn_ineq}
		\sum_{s=r}^m \nu(r,s) \bar{\alpha}_s \geq \nu(r,m) \frac{\theta(r)}{\theta(0)} \, \frac{\abs{\#\beta}^2}{\norm{\beta}^2}\text{.}
	\end{equation}
	Moreover, $\beta$ is a $t$-design if and only if Inequality~\eqref{eq:general:mendelsohn_ineq} with $r = t$ is satisfied with equality.
\end{theorem}

\begin{proof}
	Let $r\in\{0,\ldots,m\}$.
	By Cauchy--Schwarz,
	\[
		\abs{\langle \vek{1}_{X_r},W_{rm}\beta\rangle}^2 \leq \norm{\vek{1}_{X_r}}^2\cdot\norm{W_{rm}\beta}^2\text{.}
	\]
	Rewriting this expression with Lemma~\ref{lem:W_beta_scalar_prods} and $\norm{\vek{1}_{X_r}}^2 = \#X_r = \frac{\theta(0)}{\theta(r)}\nu(r,m)$, we get Inequality~\eqref{eq:general:mendelsohn_ineq}.

	Finally, equality holds in Cauchy--Schwarz for $r = t$ if and only if the two vectors $W_{tm} \beta$ and~$\vek{1}_{X_t}$ are linearly dependent.
	By Lemma~\ref{lem:general:W_design_characterization}, equivalently, $\beta$ is a $t$-design.
\end{proof}

Overall, we obtain the following characterizations of a $t$-design in terms of the averaged intersection distribution.

\begin{corollary}\label{cor:general:mendelsohn_design}
	Let $\beta\in\C^{\Omega}\setminus\{\vek{0}\}$ and let $(\bar{\alpha}_0,\ldots,\bar{\alpha}_m)$ be the averaged intersection distribution of $\beta$.
	Let $t\in\{0,\ldots,m\}$.

	Then the following statements are equivalent:
	\begin{enumerate}[(i)]
		\item $\beta$ is a $t$-design.
		\item $\displaystyle\sum_{s=t}^m \nu(t,s) \bar{\alpha}_s = \nu(t,m) \frac{\theta(t)}{\theta(0)} \, \frac{\abs{\#\beta}^2}{\norm{\beta}^2}$.
		\item $\displaystyle\sum_{s=r}^m \nu(r,s) \bar{\alpha}_s = \nu(r,m) \frac{\theta(r)}{\theta(0)} \, \frac{\abs{\#\beta}^2}{\norm{\beta}^2}$ for all $r\in\{0,\ldots,t\}$.
	\end{enumerate}
\end{corollary}

\begin{proof}
	This follows from Theorem~\ref{thm:general:design_characterize_mendelsohn}.
\end{proof}

\begin{remark}
For the classical set case of combinatorial designs in the Johnson scheme, Theorem~\ref{thm:general:design_characterize_mendelsohn} recovers \cite[Th.~1]{Hobart-1989-EuJC10[5]:445-448}.
The proof uses the same Cauchy--Schwarz argument, which we found independently.
\end{remark}

\section{A combinatorial LP bound for designs}\label{sec:bound}

As another consequence of Theorem~\ref{thm:general:design_characterize_mendelsohn}, we obtain---in the spirit of Delsarte---an LP-type lower bound on the size of $t$-designs in the set case.
We work with the \emph{condensed averaged intersection distribution} $(\bar{\alpha}_{e_0},\ldots,\bar{\alpha}_{e_n})$, discarding the zero entries $\bar{\alpha}_i$ with $i \notin\{e_0,\ldots,e_n\}$ from the Mendelsohn system.

\begin{theorem}[Combinatorial LP bound]\label{thm:general:LP_design}
	Let $D \subseteq \Omega$ be a nonempty $t$-design.
	Then its condensed averaged intersection distribution $(\bar{\alpha}_{e_0},\ldots,\bar{\alpha}_{e_n})$ is a feasible solution of the linear program
	\begin{align*}
		\sum_{i=0}^n \nu(r,e_i) x_i & = \nu(r,m) \frac{\theta(r)}{\theta(0)} \, (x_0 + \ldots + x_n) & & \text{for all $r\in\{0,\ldots,t\}$}\text{,} \\
		x_0 & = 1\text{,} \\
		x_i & \geq 0 & & \text{for all $i\in\{0,\ldots,n\}$}\text{,} \\
		\sum_{i=0}^n \nu(r,e_i) x_i & \geq \nu(r,m) \frac{\theta(r)}{\theta(0)} \, (x_0 + \ldots + x_n) & & \text{for all $r\in\{t+1,\ldots,m\}$}
	\end{align*}
	in the variable vector
	\[
		\vek{x} = (x_0,\ldots,x_n)\in \R^{n+1}
	\]
	with the objective function
	\[
		\text{minimize} \quad \vek{x} \mapsto x_0 + \ldots + x_n\text{.}
	\]
	Moreover, $\#D$ is at least the optimal value of this linear program.
\end{theorem}

\begin{proof}
	This follows from Lemma~\ref{lem:gen:alpha_bar_basics} and Theorem~\ref{thm:general:design_characterize_mendelsohn} applied to $\beta = \chi_D$, noting that in this case $\#\beta = \#D = \norm{\beta}^2$ and hence $\frac{\abs{\#\beta}^2}{\norm{\beta}^2} = \#D = \bar{\alpha}_{e_0} + \ldots + \bar{\alpha}_{e_n}$.
\end{proof}

\begin{remark}
	In the linear program of Theorem~\ref{thm:general:LP_design}, the first equality for $r=0$ simplifies to the tautology $x_0 + \ldots + x_n = x_0 + \ldots + x_n$ and can therefore be omitted.
	The same is true for the inequality $x_0 \geq 0$, which is implied by the equality $x_0 = 1$.
\end{remark}

\begin{example}
	For designs of strength $t = 1$ in the $\ell$-cycle poset from Example~\ref{ex:l_cycle}, we obtain the combinatorial LP
	\begin{align*}
		2x_0 + x_1 & = \tfrac{4}{\ell} (x_0 + x_1 + x_2)\text{,} \\
		x_0 & = 1\text{,} \\
		x_1 & \geq 0\text{,} \\
		x_2 & \geq 0\text{,} \\
		x_0 & \geq \tfrac{1}{\ell}(x_0 + x_1 + x_2)
	\end{align*}
	in the variable vector
	\[
		(x_0,x_1,x_2)\in \R^{3}
	\]
	with the objective function
	\[
		\text{minimize} \quad (x_0,x_1,x_2) \mapsto x_0 + x_1 + x_2\text{.}
	\]

	Now let us solve this LP.
	With $x_0 = 1$ and (from the first equation)
	\[
		x_2 = (\tfrac{\ell}{2} - 1) + (\tfrac{\ell}{4}  - 1) x_1\text{,}
	\]
	the value of the objective function is
	\[
		x_0 + x_1 + x_2
		= 1 + x_1 + (\tfrac{\ell}{2} - 1) + (\tfrac{\ell}{4}  - 1) x_1
		= \tfrac{\ell}{4}(2 + x_1)\text{.}
	\]
	Under the restriction $x_1 \geq 0$, the minimal possible value arises for $x_1 = 0$.
	After verifying feasibility, this leads to the unique optimal solution
	\[
		(x_0,x_1,x_2) = (1,\,0,\,\tfrac{\ell}{2} - 1)
	\]
	with the optimal value
	\[
		x_0 + x_1 + x_2 = \frac{\ell}{2}\text{.}
	\]

	Now by the combinatorial LP bound from Theorem~\ref{thm:general:LP_design}, every nonempty $1$-design $D \subseteq \Omega$ satisfies
	\[
		\#D \geq \frac{\ell}{2}\text{.}
	\]
	Example~\ref{ex:cycle_t1} shows that this bound is sharp for even $\ell$, but not for odd $\ell$.
	For even~$\ell$, the corresponding design
	\[
		D = \{\{1,2\},\{3,4\},\ldots,\{\ell-1,\ell\}\}
	\]
	has the condensed averaged intersection distribution
	\[
		(\bar{\alpha}_2, \bar{\alpha}_1, \bar{\alpha}_0) = (1,\, 0,\, \tfrac{\ell}{2} - 1)\text{,}
	\]
	which indeed matches the optimal solution of the LP.
\end{example}

The following lemma is a straightforward result from linear optimization.

\begin{lemma}\label{lem:poset_lp_dual}
	In standard form with all variable terms on the left-hand side and all constant terms on the right-hand side of the equations and inequalities, the LP from Theorem~\ref{thm:general:LP_design} has the form
	\begin{center}
		minimize \quad $1 + x_1 + \ldots + x_n$
	\end{center}
	with variables $x_1,\ldots,x_n \in \R$ subject to
	\begin{align*}
		x_i & \geq 0 & & 1 \leq i \leq n, \\
		\sum_{i=1}^n g_r(e_i) x_i & = -g_r(m) & & 1 \leq r \leq t\text{,} \\
		\sum_{i=1}^n g_r(e_i) x_i & \geq -g_r(m) & & t+1 \leq r \leq m{,} \\
	\end{align*}
	where
	\[
		g_r(s) \coloneqq \nu(r,s) - \nu(r,m) \frac{\theta(r)}{\theta(0)}\text{.}
	\]

	The dual of this LP is
	\begin{center}
		maximize \quad $1 + g_1(m)y_1 + \ldots + g_m(m)y_m$
	\end{center}
	with variables $y_1,\ldots,y_m \in \R$ subject to
	\begin{align*}
			y_r & \leq 0 & & t+1 \leq r \leq m\text{,} \\
			1+\sum_{r=1}^m g_r(e_i) y_r & \geq 0, & & 1 \leq i \leq n\text{.} \\
	\end{align*}
\end{lemma}

\begin{remark}
	Since $\theta(0) \geq \theta(1) \geq \ldots \geq \theta(m)$,
	\[
		g_r(m)
		= \nu(r,m) \left(1-\frac{\theta(r)}{\theta(0)}\right) \geq 0
	\]
	for all $r\in\{1,\ldots,m\}$.
	Hence, the dual objective favors large values of the variables $y_r$.
	While the variables $y_{t+1},\ldots,y_m$ are bounded above by $0$, the variables $y_1,\ldots,y_t$ may be positive in an optimal solution.

	We further record the following boundary values.
	For all $s\in\{0,\ldots,m\}$, we have
	\[
		g_0(s) = \nu(0,s) - \nu(0,m) \frac{\theta(0)}{\theta(0)} = 0\text{.}
	\]
	Moreover, for all $r \in \{1,\ldots,m\}$, we have
	\[
		g_r(r) = 1 - \nu(r,m) \frac{\theta(r)}{\theta(0)} = 1 + g_r(0)\text{,}
	\]
	and, since $\nu(r,s) = 0$ whenever $s < r$, we have
	\[
		g_r(r-1) = \ldots = g_r(1) = g_r(0) = -\nu(r,m) \frac{\theta(r)}{\theta(0)} \leq 0\text{.}
	\]
\end{remark}

\begin{example}\label{ex:lp_t=0}
	For $t = 0$, the primal and dual LPs from Lemma~\ref{lem:poset_lp_dual} have the feasible solutions
	\[
		(x_0,\ldots,x_n) = (1,0,\ldots,0)
		\qquad\text{and}\qquad
		(y_1,\ldots,y_m) = (0,0,\ldots,0)\text{,}
	\]
	respectively, both with objective value $1$.
	Hence, by weak duality, both solutions are optimal and the common optimal value is $1$.
	The primal optimal solution is unique, since $x_0 = 1$ and $x_i \geq 0$ for all $i\in\{1,\ldots,n\}$.
\end{example}

\begin{lemma}\label{lem:lp_value_lambda_1}
	Let $t \in \{0,\ldots,m\}$.
	Then the optimal value of the LP in Theorem~\ref{thm:general:LP_design} is at least
	\[
		\frac{\theta(0)}{\theta(t)}\text{,}
	\]
	which is the size of a $t$-design of index $\lambda = 1$.
\end{lemma}

\begin{proof}
	For $t=0$, the assertion follows from Example~\ref{ex:lp_t=0}.
	Now let $t\in\{1,\ldots,m\}$.
	Let $y_r = 0$ for all $r\in\{1,\ldots,m\} \setminus \{t\}$ and $y_t = \frac{\theta(0)}{\nu(t,m)\theta(t)}$.
	Clearly, $y_r \leq 0$ for all $r\in\{t+1,\ldots,m\}$.
	Moreover, using that
	\begin{equation}\label{lp:triv_dual_bound_helper}
		g_t(s) y_t
		= \left(\nu(t,s) - \nu(t,m) \frac{\theta(t)}{\theta(0)}\right)\frac{\theta(0)}{\nu(t,m)\theta(t)}
		= \frac{\theta(0) \nu(t,s)}{\theta(t) \nu(t,m)} - 1\text{,}
	\end{equation}
	we have
	\[
		1 + \sum_{r=1}^m g_r(e_i) y_r = \frac{\theta(0) \nu(t,e_i)}{\theta(t) \nu(t,m)} \geq 0
	\]
	for all $i\in\{1,\ldots,n\}$.
	Hence, $(y_1,\ldots,y_m)$ is a feasible solution of the dual LP from Lemma~\ref{lem:poset_lp_dual}.

	Using Equation~\eqref{lp:triv_dual_bound_helper}, the associated value of the dual LP is
	\[
		1 + g_t(m) y_t
		= \frac{\theta(0)}{\theta(t)}\text{.}
	\]
	Hence, by weak duality, the optimum value of the primal LP is at least $\frac{\theta(0)}{\theta(t)}$, which is the size of a $t$-design of index $1$.
\end{proof}

\begin{remark}\label{rem:lp_trivial_char_teaser}
	Combining Theorem~\ref{thm:general:LP_design} with Lemma~\ref{lem:lp_value_lambda_1} yields the trivial bound $\lambda\geq1$ for every nonempty simple $t$-design.
	It is therefore natural to investigate when the LP bound is \emph{trivial}, i.\,e., when its optimum equals the value $\frac{\theta(0)}{\theta(t)}$ corresponding to index $1$, and when one may hope for a sharper bound on $\lambda$.

	In short $q$-Hamming schemes, Steiner systems, i.\,e., designs with $\lambda=1$, exist for every strength $t\in\{0,\ldots,m\}$; they correspond to MRD codes.
	Their existence forces the combinatorial LP to yield precisely the trivial bound for these semilattices.
	Since the LP tests only the feasibility of the averaged intersection distribution represented by its variables, not whether this distribution is realizable by an actual design, this mechanism can be taken one step further:
	By~\cite[Th.~5]{Kiermaier-Klawuhn-2026-arXiv:2608.14437}, the block-intersection distribution of a putative Steiner system is uniquely determined.
	Whenever this distribution is feasible, the LP clearly cannot exclude the value corresponding to $\lambda=1$, and its optimum therefore equals this value.

	This observation is the basis for the following theorem, which characterizes the cases in which the trivial bound $\lambda\geq1$ is indeed the exact bound yielded by the LP.
\end{remark}

\pagebreak
\begin{theorem}\label{thm:lp_trivial_char}
	Let $0 \leq t \leq m$.
	Then the following are equivalent:
	\begin{enumerate}[(i)]
		\item\label{thm:lp_trivial_char:trivial}
		The combinatorial LP bound for the size of $t$-designs is trivial.

		\item\label{thm:lp_trivial_char:dist}
		The numbers%
		\footnote{Recall that $\nu'(r,s)$ denotes the $(r,s)$-entry of $(\nu)^{-1}$.}
		\[
			c_r = \begin{cases}
				\displaystyle \sum_{s=r}^{t-1} \nu'(r,s)\nu(s,m) \left(\frac{\theta(s)}{\theta(t)}-1\right) & \text{if } r\in\{0,\ldots,t-1\}\text{,} \\
				0 & \text{if } r \in \{t,\ldots,m-1\}\text{,} \\
				1 & \text{if } r = m\text{.} \\
			\end{cases}
		\]
		are nonnegative, and $c_r = 0$ whenever $r$ does not occur as a meet height of two elements of $\Omega$.
	\end{enumerate}
	In this case, the unique optimal solution is given by $(x_0,\ldots,x_n) = (c_{e_0},\ldots,c_{e_n})$.
\end{theorem}

\begin{proof}
	\enquote{\ref{thm:lp_trivial_char:trivial} $\Rightarrow$ \ref{thm:lp_trivial_char:dist}}:
	Let $(x_0,\ldots,x_n)$ be an arbitrary feasible solution with the trivial objective value $\frac{\theta(0)}{\theta(t)}$.
	Extend the solution to all heights by putting
	\[
		b_r =
		\begin{cases}
			x_i, & \text{if $r=e_i$ for some $i\in\{0,\ldots,n\}$,}\\
			0,   & \text{if $r$ does not occur as a meet height.}
		\end{cases}
	\]
	Then $b_m = x_0 = 1$, $b_r\geq0$ for all $r\in\{0,\ldots,m\}$, and $b_0 + \ldots + b_m = x_0 + \ldots + x_n = \frac{\theta(0)}{\theta(t)}$.

	Subtracting $\nu(r,m) b_m = \nu(r,m)$ from both sides of each equality constraint yields
	\begin{equation}\label{eq:lp_trivial_char:trivial:i_to_ii_helper}
		\sum_{s=r}^{m-1}\nu(r,s)b_s = \nu(r,m) \left(\frac{\theta(r)}{\theta(t)} - 1\right)
	\end{equation}
	for every $r\in\{0,\ldots,t\}$.
	For $r = t$, the right-hand side vanishes, and since $\nu(t,s) > 0$ for $s\geq t$ and all $b_s$ are nonnegative, it follows that
	\[
		b_t = \cdots = b_{m-1} = 0\text{.}
	\]
	Hence, Equation~\eqref{eq:lp_trivial_char:trivial:i_to_ii_helper} reduces to
	\[
		\sum_{s=r}^{t-1}\nu(r,s)b_s = \nu(r,m) \left(\frac{\theta(r)}{\theta(t)} - 1\right)
	\]
	for all $r\in\{0,\ldots,t-1\}$.
	Now $\nu$-inversion from Lemma~\ref{lem:nu_inversion} yields
	\[
		b_r = \sum_{s=r}^{t-1} \nu'(r,s)\nu(s,m) \left( \frac{\theta(s)}{\theta(t)}-1 \right)
	\]
	for every $r\in\{0,\ldots,t-1\}$ and, altogether, $b_r = c_r$ for all $r\in\{0,\ldots,m\}$.

	Since the numbers $b_r$ are nonnegative and vanish at all nonoccurring meet heights, the same is true of the numbers $c_r$.
	Moreover, $x_i=b_{e_i}=c_{e_i}$ for all $i\in\{0,\ldots,n\}$, so every optimal solution is the one stated in the theorem, which also proves its uniqueness.

	\enquote{\ref{thm:lp_trivial_char:dist} $\Rightarrow$ \ref{thm:lp_trivial_char:trivial}}:
	Suppose that the numbers $c_0,\ldots,c_m$ from Part~\ref{thm:lp_trivial_char:dist} have the stated properties.
	For all $i\in\{0,\ldots,n\}$, define $x_i = c_{e_i} \geq 0$.
	By $e_0 = m$, we have $x_0 = c_m = 1$.

	If $t=0$, then $c_0=\cdots=c_{m-1}=0$ and $c_m=1$.
	Consequently, $(x_0,\ldots,x_n)=(1,0,\ldots,0)$ is feasible and has objective value $1=\frac{\theta(0)}{\theta(0)}$, which is optimal by Lemma~\ref{lem:lp_value_lambda_1}.
	It remains to consider $t\geq 1$.

	Applying $\nu$-inversion from Lemma~\ref{lem:nu_inversion} to the definition of the numbers $c_0,\ldots,c_{t-1}$, we get
	\begin{equation}\label{eq:lp_trivial_char:trivial:ii_to_i_helper}
		\sum_{s=r}^{t-1}\nu(r,s)c_s = \nu(r,m) \left( \frac{\theta(r)}{\theta(t)}-1 \right)
	\end{equation}
	for every $r\in\{0,\ldots,t-1\}$.
	In particular, for $r=0$, using $\nu(0,s) = 1$ for every $s\in\{0,\ldots,m\}$, this gives the objective value
	\[
		\sum_{i=0}^n x_i
		= c_m + \sum_{s=0}^{t-1}c_s
		= 1 + \left(\frac{\theta(0)}{\theta(t)}-1\right)
		= \frac{\theta(0)}{\theta(t)}\text{.}
	\]

	Similarly, for $r\in\{1,\ldots,t-1\}$, Equation~\eqref{eq:lp_trivial_char:trivial:ii_to_i_helper} yields
	\[
		\sum_{i=0}^n\nu(r,e_i)x_i
		= \nu(r,m) + \sum_{s=r}^{t-1}\nu(r,s)c_s
		= \nu(r,m)\frac{\theta(r)}{\theta(t)}
		= \nu(r,m)\frac{\theta(r)}{\theta(0)} \sum_{i=0}^n x_i\text{.}
	\]
	Thus, the equality constraints for $r\in\{1,\ldots,t-1\}$ hold.

	For $r\in\{t,\ldots,m\}$, the facts that $\nu(r,s) = 0$ for $s < r$ and that $c_t = \ldots = c_{m-1} = 0$ imply
	\[
		\sum_{i=0}^n\nu(r,e_i)x_i
		= \sum_{s=0}^m \nu(r,s) c_s
		= \nu(r,m)
		= \nu(r,m)\cdot \frac{\theta(t)}{\theta(r)}\cdot \frac{\theta(r)}{\theta(0)}\sum_{i=0}^n x_i\text{,}
	\]
	which yields the equality constraint for $r = t$ and, by $\theta(r)\leq\theta(t)$, the inequality constraints for $r\in\{t+1,\ldots,m\}$.

	Therefore, $(x_0,\ldots,x_n)$ is a feasible solution of the trivial objective value $\frac{\theta(0)}{\theta(t)}$.
	Together with Lemma~\ref{lem:lp_value_lambda_1}, the solution is optimal.
\end{proof}

\begin{remark}
	In Theorem~\ref{thm:lp_trivial_char}, the numbers $c_r$ formally play the role of the averaged intersection distribution $\bar{\alpha}_r$, although no underlying function, and hence no actual intersection distribution, is assumed.
	The trivial objective value corresponds to $\lambda = 1$, that is, to a Steiner system of strength $t$.
	Consequently, the distribution given in Theorem~\ref{thm:lp_trivial_char}\ref{thm:lp_trivial_char:dist} coincides with the unique block-intersection distribution of Steiner systems of strength $t$, as determined in~\cite[Th.~5]{Kiermaier-Klawuhn-2026-arXiv:2608.14437}; see also Remark~\ref{rem:lp_trivial_char_teaser}.
\end{remark}

\begin{corollary}\label{cor:lp_t=1}
	Let $m \geq 1$.
	For $t=1$, the combinatorial LP bound is trivial if and only if
	\begin{enumerate}[(i)]
		\item
			$0$ occurs as a meet height%
			\footnote{
				This includes all short semilattices $(X,{\leq})$.
			}
			or
		\item
			$\theta(0)=\theta(1)$.
	\end{enumerate}
	In this case, its unique optimal solution is given by
	\[
		x_i = \begin{cases}
			1 & \text{if $i=0$,}\\
			\frac{\theta(0)}{\theta(1)}-1 & \text{if $e_i=0$,}\\
			0 & \text{otherwise.}
		\end{cases}
	\]
\end{corollary}

\begin{proof}
	For $t=1$, the numbers from Theorem~\ref{thm:lp_trivial_char} are
	\[
		c_0=\frac{\theta(0)}{\theta(1)}-1,\qquad
		c_1=\cdots=c_{m-1}=0,\qquad c_m=1.
	\]
	They are nonnegative, so the condition in Theorem~\ref{thm:lp_trivial_char}\ref{thm:lp_trivial_char:dist} is satisfied if and only if either $0$ occurs as a meet height or $c_0=0$, the latter being equivalent to $\theta(0)=\theta(1)$.
	The stated unique optimal solution follows directly from $x_i=c_{e_i}$.
\end{proof}

\begin{example}
	The non-short Johnson semilattice $J(3,2)$ has regularity parameters $\theta(0) = 3$ and $\theta(1) = 2$ and does not have meet height $0$.
	Hence, by Corollary~\ref{cor:lp_t=1}, its LP optimum is strictly larger than $\frac{\theta(0)}{\theta(1)} = \frac{3}{2}$.

	Indeed, the occurring meet heights are $e_0=2$ and $e_1=1$, and the equality constraint for $r=1$ is $\frac{2}{3} x_0 - \frac{1}{3} x_1 = 0$.
	Since $x_0 = 1$, this forces $x_1=2$.
	The remaining inequality holds with equality.
	Thus, the LP has optimal value $3$ with the unique optimal solution $(1,2)$.
	Hence, every nonempty simple $1$-design has size at least $3$.

	Combinatorially, this bound is sharp: such a design is necessarily complete, consisting of all three $2$-subsets of the underlying $3$-element set.
\end{example}

We conclude this section with the case $t=2$.
To avoid additional technicalities, we restrict ourselves to short semilattices.

\begin{corollary}\label{cor:lp_t=2}
	Let $(X,{\leq})$ be a short finite regular semilattice of height $m \geq 2$.
	For $t=2$, the combinatorial LP bound is trivial if and only if%
	\footnote{
		In short regular semilattices, $\theta(1) > \theta(2)$, so the denominator does not vanish.
	}
	\[
		\nu(1,m) \leq \frac{\theta(0)-\theta(2)}{\theta(1)-\theta(2)}\text{.}
	\]
	In this case, its unique optimal solution is
	\begin{align*}
		x_0 & = 1, \\
		x_1=\cdots=x_{n-2}& =0, \\
		x_{n-1} & = \nu(1,m) \left( \frac{\theta(1)}{\theta(2)}-1 \right), \\
		x_n & = \left(\frac{\theta(0)}{\theta(2)} - 1\right) - \nu(1,m) \left( \frac{\theta(1)}{\theta(2)}-1 \right)\text{.}
	\end{align*}
\end{corollary}

\begin{proof}
	Since $(X,{\leq})$ is short, the final two occurring meet heights are $e_{n-1}=1$ and $e_n=0$.
	For $t=2$, the numbers from Theorem~\ref{thm:lp_trivial_char} are
	\[
		c_0 = \left(\frac{\theta(0)}{\theta(2)}-1\right) - \nu(1,m) \left(\frac{\theta(1)}{\theta(2)}-1\right)
		\qquad\text{and}\qquad
		c_1 = \nu(1,m) \left(\frac{\theta(1)}{\theta(2)}-1\right)\text{,}
	\]
	while $c_2=\cdots=c_{m-1}=0$ and $c_m=1$.
	Here, $c_1 \geq 0$, and $c_0 \geq 0$ is equivalent to
	\[
		\nu(1,m) \leq \frac{\frac{\theta(0)}{\theta(2)}-1}{\frac{\theta(1)}{\theta(2)}-1} = \frac{\theta(0)-\theta(2)} {\theta(1)-\theta(2)}\text{.}
	\]
	The assertion and the stated unique optimal solution now follow from Theorem~\ref{thm:lp_trivial_char}.
\end{proof}

\section{Delsarte theory in regular semilattices}\label{sec:delsarte}
All results in Section~\ref{sec:design_characterization} were derived in an essentially combinatorial way.
However, there are evident connections to Delsarte theory~\cite{Delsarte-1973-PhilRRSuppl10,Delsarte-1976-JCTSA20[2]:230-243}, where the top level $\Omega$ carries an association scheme.
In particular, the matrices $\Delta_r$ are essentially the adjacency matrices, and the averaged intersection distribution corresponds to the inner distribution.
After outlining the situation in~\cite{Delsarte-1976-JCTSA20[2]:230-243}, we will investigate this connection further.

In this section, $(X,{\leq})$ is a finite Delsarte-regular $\wedge$-semilattice, as defined below.
We retain all notation introduced in the previous three sections, including in particular the integer $n$ and the heights $m = e_0 > e_1 > \ldots > e_n$.

The following regularity property is tailored to ensure that the meet structure on $X$ induces an association scheme on the top level~$\Omega$ (see Fact~\ref{fct:pi_implies_ass_scheme}).

\begin{definition}\label{def:delsarte_regular}
	Let $(X,\leq)$ be a finite $\wedge$-semilattice with bottom element $\bot$ and let $m = h(X)$.
	We define the following regularity property.
	\begin{enumerate}
		\customitem{(R$\pi$)}\label{regular:pi}
		For all $r,s,t\in\{0,\ldots,m\}$ for which there exists a pair $(a,b)\in (X_s \times \Omega)$ with $a \wedge b \in X_r$, the number
		\[
			\pi(r,s,t) = \#\{(x,y) \in X_t \times \Omega \mid a \leq y\text{ and }x\leq y\text{ and }x \leq b\}
		\]
		is constant over all choices of $(a,b)\in (X_s \times \Omega)$ with $a \wedge b \in X_r$.
	\end{enumerate}
	A finite poset $(X,\leq)$ is called \emph{Delsarte-regular} if it is a regular $\wedge$-semilattice satisfying, in addition, the regularity property~\ref{regular:pi}.
\end{definition}

\pagebreak

For triples $r,s,t$ for which $\pi(r,s,t)$ is defined, necessarily $r\leq s$.
In the important special case that the semilattice $(X,{\leq})$ is additionally short, the condition $r\leq s$ is also sufficient.
Note that the function $\pi$ is recovered from $\theta$ as $\theta(r) = \pi(r,r,0)$.

\begin{remark}\label{rem:l_cycle_pi}
	The additional regularity property \ref{regular:pi} is indeed a proper restriction.
	All $\ell$-cycle posets $(X,{\subseteq})$ from Example~\ref{ex:l_cycle} are regular $\cap$-semilattices.
	One checks that, for $\ell \in \{3,4\}$, regularity property~\ref{regular:pi} also holds.
	However, for $\ell \geq 5$, property~\ref{regular:pi} fails in the case $\pi(0,1,1)$:
	For the feasible pair $(a,b) = (\{3\},\{1,2\})$, we get
	\[
		\{(x,y) \in X_1 \times \Omega \mid \{3\} \subseteq y\text{ and }x\subseteq y\text{ and }x \subseteq \{1,2\}\}
		= \{(\{2\},\{2,3\})\}\text{,}
	\]
	while for the feasible pair $(a,b) = (\{4\},\{1,2\})$, we get
	\[
		\{(x,y) \in X_1 \times \Omega \mid \{4\} \subseteq y\text{ and }x\subseteq y\text{ and }x \subseteq \{1,2\}\}
		= \emptyset\text{.}
	\]
\end{remark}

\begin{fact}[{{\cite[Th.~7]{Delsarte-1976-JCTSA20[2]:230-243}}}]\label{fct:pi_implies_ass_scheme}
Let $(X,{\leq})$ be a finite Delsarte-regular $\wedge$-semilattice of height $m = h(X)$.
For each $i\in\{0,\ldots,n\}$, define the relation $R_i$ on $\Omega$ by
\[
	x \mathrel{R_i} y \iff h(x\wedge y) = e_i\text{.}
\]
Then $\mathcal{R} = \{R_0,\ldots,R_n\}$ is a symmetric $n$-class association scheme on $\Omega$.%
\footnote{
	Now the reason for ordering the numbers $e_i$ in descending order becomes clear:
	The relation $R_0$ is the identity relation, as is customary in the theory of association schemes, and moreover, the order of the relations matches the metric structure of many association schemes obtained in this way.
}
\end{fact}

Following Delsarte theory from \cite{Delsarte-1973-PhilRRSuppl10}, the Bose--Mesner algebra $\mathcal{B}$ of the association scheme~$\mathcal{R}$ has two distinguished bases:
The basis $\mathcal{D} = \{D_0,\ldots,D_n\}$ consisting of the adjacency matrices $D_i\in\C^{\Omega\times \Omega}$ of $R_i$, and the basis $\mathcal{E}$ of its primitive idempotents.
To define an order on the elements of $\mathcal{E}$, one proceeds as follows:
It is shown that for every $r\in\{0,\ldots,m\}$, the positive semidefinite matrices $W_{rm}^{\ast} W_{rm}$ are in $\mathcal{B}$.
Recursively defining $p_k$ as the smallest nonnegative integer such that $(W_{p_0m}^{\ast} W_{p_0m},\ldots,W_{p_km}^{\ast} W_{p_km})$ is linearly independent, we get a sequence of integers $0 = p_0 < p_1 < \ldots < p_n \leq m$.
Now with
\[
	C_k = W_{p_km}^{\ast} W_{p_km}\text{,}
\]
it is shown that there is a unique order $E_0,\ldots,E_n$ of the primitive idempotents such that
\begin{equation}\label{eq:C_vs_E_order}
	\langle C_0,\ldots,C_k\rangle_{\C} = \langle E_0,\ldots,E_k\rangle_{\C}
\end{equation}
for all $k\in\{0,\ldots,n\}$.%
\footnote{
	In the notation of \cite{Delsarte-1976-JCTSA20[2]:230-243}, our matrices $C_k$ correspond to $C_{p_k}$ or $E_k$, while our matrices $E_k$ correspond to $J_k$.
	We decided to deviate from Delsarte's notation in order to reserve the standard notation $E_k$ for the primitive idempotents.
}
We have the orthogonal decomposition $\C^{\Omega} = V_0 \oplus \ldots \oplus V_n$, where $V_k$ is the column space of $E_k$.
We remark that the underlying semilattices are short in many standard examples, including the ($q$-)Johnson and ($q$-)Hamming schemes in their usual parameter ranges.
In the short case, we have $m = n$, $e_i = m-i$, and $p_k = k$, which leads to further simplifications in subsequent expressions.

\begin{remark}\label{rem:pi_vs_association_scheme}
	Note that the converse of Fact~\ref{fct:pi_implies_ass_scheme} fails in general.
	The $5$-cycle semilattice $(X,{\subseteq})$ from Example~\ref{ex:l_cycle} serves as a counterexample.
	As we have seen in Remark~\ref{rem:l_cycle_pi}, the regularity property~\ref{regular:pi} is violated, but the corresponding set $\mathcal{R}$ of relations nonetheless forms an association scheme, since the graph $R_1$ on $\Omega$ is a $5$-cycle and hence strongly regular.

	However, there is little hope that this example can be covered by a variation of Fact~\ref{fct:pi_implies_ass_scheme} based on a relaxation of property~\ref{regular:pi}, since it is of a different structural nature.
	Delsarte showed that the association schemes arising from Fact~\ref{fct:pi_implies_ass_scheme} have integral eigenvalues \cite[Th.~9]{Delsarte-1976-JCTSA20[2]:230-243}, which is not true for the $5$-cycle scheme.
	Moreover, Equation~\eqref{eq:C_vs_E_order} cannot hold here, since the span $\langle C_0, C_1\rangle_{\C}$ is not closed under multiplication.

	For $\ell \geq 6$, the $\ell$-cycle is not strongly regular, and consequently, the $\ell$-cycle poset does not yield an association scheme $\mathcal{R}$ on $\Omega$.
	This shows that not every finite regular semilattice yields an association scheme on $\Omega$.
\end{remark}

\begin{definition}
	Given an ordering $E_0,\ldots,E_n$ of the primitive idempotents of an association scheme $\mathcal{R}$ on a base set $\Omega$, a function $\beta : \Omega \to \C$ is called a \emph{Delsarte $t$-design} if $E_k \beta = \vek{0}$ for all $k\in\{1,\ldots,t\}$.
	Equivalently, with respect to the orthogonal decomposition $V_0 \oplus \ldots \oplus V_n$, where $V_k = \im E_k$ are the eigenspaces of $\mathcal{R}$, the components of $\beta$ in $V_1,\ldots,V_t$ vanish.
	Hence, the space of all Delsarte $t$-designs is $V_0 \oplus V_{t+1} \oplus V_{t+2} \oplus \ldots \oplus V_n$.
\end{definition}

\begin{fact}[{{\cite[Th.~13]{Delsarte-1976-JCTSA20[2]:230-243}}}]\label{fct:poset_des_vs_delsarte_des}
	Let $(X,{\leq})$ be a finite Delsarte-regular $\wedge$-semilattice and let $\beta\in\C^{\Omega}\setminus\{\vek{0}\}$.
	For $t \in \{0,\ldots,m\}$, define%
	\footnote{
		In the short case, $t'=t$.
	}
	\[
		t' = \max{\{k\in \{0,\ldots,n\}}\mid p_k\leq t\}\text{.}
	\]

	Then $\beta$ is a poset $t$-design in the sense of Definition~\ref{def:poset_design} if and only if $\beta$ is a Delsarte $t'$-design in the association scheme arising from Fact~\ref{fct:pi_implies_ass_scheme}, with respect to the ordering of the eigenspaces determined by the numbers $p_k$.
\end{fact}

\begin{remark}
	This provides another entry in the list of essential structural differences between the association scheme on the $5$-cycle poset and those arising from Delsarte-regular $\wedge$-semilattices.
	For the $5$-cycle poset, Delsarte $1$-designs and poset $1$-designs do not coincide.
	Indeed, Lemma~\ref{lem:general:W_design_characterization} shows that all poset $1$-designs are constant.
	Once $V_0=\langle\vek 1_\Omega\rangle_{\C}$ is fixed, the two remaining eigenspaces can be labeled $V_1$ and $V_2$ in either order.
	Since $\dim(V_1) = \dim(V_2) = 2$, the space of Delsarte $1$-designs has dimension $\dim(V_0 \oplus V_2) = 3$ for either labeling.
	More concretely, the two nontrivial eigenspaces can be labeled such that, for each $k\in\{1,2\}$, the space $V_k$ is spanned by the functions
	\[
		\{j,j+1\} \mapsto \cos(2\pi kj/5)
		\qquad\text{and}\qquad
		\{j,j+1\} \mapsto \sin(2\pi kj/5)\text{,}
	\]
	where $j\in\{0,\ldots,4\}$ and the expression $j+1$ is taken modulo $5$.

	This difference disappears, however, when one restricts to rational-valued designs and, in particular, to integer-valued or simple designs.
	We show that every Delsarte $1$-design $\beta\colon\Omega\to\Q$ is constant and hence also a poset $1$-design.
	For simplicity, we identify each element $\{j,j+1\}$ of $\Omega$ with $j\in\mathbb{Z}/5\mathbb{Z}$.
	Depending on the chosen ordering of the two nontrivial eigenspaces, there is a $k\in\{1,2\}$ such that the component of $\beta$ in $V_k$ vanishes.
	By the orthogonality of the eigenspace decomposition, we have $\beta \perp V_k$.
	With $\zeta = e^{2\pi\I/5}$, the eigenspace $V_k$ contains the function $\gamma: j\to\zeta^{-kj}$.
	Hence,
	\[
		0
		= \langle \gamma, \beta\rangle
		= \sum_{j=0}^4 \beta(j)\zeta^{kj}\text{.}
	\]
	Thus, the primitive fifth root of unity $\zeta^k$ is a root of the polynomial $f = \sum_{j=0}^4\beta(j) X^j\in\Q[X]$ of degree at most $4$.
	Since the minimal polynomial $\Phi_5=1+X+X^2+X^3+X^4$ of $\zeta^k$ over $\Q$ has degree $4$, necessarily $f = c\Phi_5$ for some $c\in\Q$.
	Hence, all coefficients of $f$ are equal.
	Therefore, $\beta$ is constant.
	We remark that this phenomenon is related to the role of Galois conjugacy in rational Delsarte designs, as investigated in~\cite{Lansdown-Martin-2026-CanadMathBull69[3]:726-745}.
\end{remark}

The change-of-basis matrices from $\mathcal{E}$ to $\mathcal{D}$ and vice versa define the eigenvalues $P_i(k)$ and $Q_k(i)$ of the association scheme $\mathcal{R}$ as
\begin{equation}\label{eq:eigenvalues}
	D_i = \sum_{k=0}^n P_i(k) E_k
	\qquad\text{and}\qquad
	\#\Omega \cdot E_k = \sum_{i=0}^n Q_k(i) D_i
\end{equation}
for all $i\in\{0,\ldots,n\}$ and all $k\in\{0,\ldots,n\}$, respectively.
The resulting matrices $P = (P_i(k))_{i,k\in\{0,\ldots,n\}}$ and $Q = (Q_k(i))_{k,i\in\{0,\ldots,n\}}$ are the \emph{eigenmatrices} of the association scheme $\mathcal{R}$.

As seen above, the Bose--Mesner algebra of an association scheme on a finite Delsarte-regular semilattice has yet another distinguished basis, namely $\mathcal C=\{C_0,\ldots,C_n\}$.
Since the matrices $C_k=W_{p_km}^{\ast}W_{p_km}$ are Gram matrices, we call $\mathcal C$ the \emph{Gram basis}.
By \cite[Lem.~6]{Delsarte-1976-JCTSA20[2]:230-243}
\begin{equation}\label{eq:C_to_D}
	W_{rm}^{\ast} W_{rm} = \sum_{i=0}^n \nu(r, e_i) D_i\text{,}
\end{equation}
so the matrix $(\nu)$, restricted to the row indices $p_k$ and the column indices $e_i$, describes the transformation from $\mathcal{D}$ to $\mathcal{C}$.
For $r\in\{0,\ldots,m\}$, the basis expansion of $W_{rm}^{\ast} W_{rm}\in\mathcal{B}$ with respect to $\mathcal{E}$ defines coefficients $\bar{\rho}(r,\ell)\in \R$ such that
\begin{equation}\label{eq:rho_bar_def}
	W_{rm}^{\ast} W_{rm} = \sum_{\ell=0}^n \bar\rho(r,\ell) E_\ell\text{.}
\end{equation}
By the definition of the numbers $p_k$ and the ordering of the matrices $E_\ell$, if $k$ is the largest index satisfying $p_k \leq r$, then $W_{rm}^{\ast} W_{rm} \in \langle E_0,\ldots,E_k\rangle$; hence $\bar\rho(r,\ell) = 0$ whenever $p_\ell > r$.
By
\[
	 W_{rm}^{\ast} W_{rm} E_\ell = \sum_{k = 0}^n \bar\rho(r,k) E_k E_\ell = \bar\rho(r,\ell) E_\ell\text{,}
\]
the numbers $\bar\rho(r,\ell)$ are eigenvalues of the positive semidefinite matrix $W_{rm}^{\ast} W_{rm}$ and hence nonnegative.
The coefficients of the basis change from $\mathcal{E}$ to $\mathcal{C}$
\begin{equation}\label{eq:C_to_E}
	C_k = \sum_{\ell=0}^n \rho(k,\ell) E_{\ell}\text{.}
\end{equation}
are given by $\rho(k,\ell) = \bar\rho(p_k,\ell)$.%
\footnote{
	Compared with Delsarte~\cite{Delsarte-1976-JCTSA20[2]:230-243}, we interchange the roles of $r$ and $k$, so that the transformation takes the standard matrix--vector product form.
}
By the corresponding property of the numbers $\bar\rho$, the $(n+1)\times (n+1)$ matrix
\[
	R = (\rho(k,\ell))_{k,\ell\in\{0,\ldots,n\}}
\]
is lower triangular and, as the transformation matrix of a basis change, invertible.
Hence, $\rho(k,k) \neq 0$ for all $k\in\{0,\ldots,n\}$.

\section{Inner, dual, and \texorpdfstring{$\nu$}{ν}-distribution}\label{sec:distributions}
An association scheme is commonly understood to have two complementary sides.
On the combinatorial side, one works with the relations, or graphs, themselves; algebraically, this is captured by the adjacency basis $\mathcal D=\{D_0,\ldots,D_n\}$ of the Bose--Mesner algebra.
On the spectral side, one works with the simultaneous eigenspace decomposition, captured by the primitive idempotent basis $\mathcal E=\{E_0,\ldots,E_n\}$.
The spectral side usually has no analogous direct combinatorial interpretation, but its distinct algebraic perspective often reveals properties that are not apparent on the combinatorial side.

In our setting of a finite Delsarte-regular $\wedge$-semilattice $(X,{\leq})$ as in Section~\ref{sec:delsarte}, the Gram basis $\mathcal C=\{C_0,\ldots,C_n\}$ provides a third distinguished basis.
It is inherently connected to both sides and can be viewed as a bridge.
On the one hand, each $C_k=W_{p_k m}^{\ast} W_{p_k m}$ is defined directly from the incidence structure of the underlying semilattice and is therefore combinatorial.
On the other hand, Equation~\eqref{eq:C_vs_E_order} shows that $\mathcal C$ is tightly aligned with the spectral side.

By Equation~\eqref{eq:eigenvalues}, the eigenmatrices encode the change between the combinatorial basis $\mathcal D$ and the spectral basis $\mathcal E$.
Care is needed with the direction:
$P$ expands the adjacency matrices in the primitive idempotent basis, while $\frac{1}{\#\Omega}Q$ gives the reverse expansion.
When the same change of basis is applied to the distributions considered below, the directions are reversed: $Q$ transforms them from the $\mathcal D$-side to the $\mathcal E$-side, while $P$ transforms them from the $\mathcal E$-side to the $\mathcal D$-side.

\begin{figure}
  \centering
  \begin{tikzpicture}[
    >=latex,
    topbox/.style={
      draw,
      rectangle,
      align=center,
      text width=40mm,
      minimum height=19mm,
      inner xsep=4pt,
      inner ysep=5pt
    },
    bottombox/.style={
      draw,
      rectangle,
      align=center,
      text width=55mm,
      minimum height=19mm,
      inner xsep=4pt,
      inner ysep=5pt
    },
    transformation/.style={
      ->,
      semithick,
      shorten <=4pt,
      shorten >=4pt
    }
  ]
    \node[topbox] (D) at (-3.5,0) {
      \emph{combinatorial side}\\
      adjacency basis $\mathcal D$\\
      inner distribution $\vek a$
    };

    \node[topbox] (E) at (3.5,0) {
      \emph{spectral side}\\
      idempotent basis $\mathcal E$\\
      dual distribution $\hat{\vek a}$
    };

    \node[bottombox] (C) at (0,-3.7) {
      \emph{bridge}\\
      Gram basis $\mathcal C$\\
      condensed $\nu$-distribution $\vek w$
    };

    \draw[transformation]
      ([yshift=3pt]D.east)
      to[bend left=12]
      node[above] {$Q$}
      ([yshift=3pt]E.west);

    \draw[transformation]
      ([yshift=-3pt]E.west)
      to[bend left=12]
      node[below] {$\tfrac{1}{\#\Omega}P$}
      ([yshift=-3pt]D.east);

    \coordinate (Cleft) at
      ($(C.north west)!1/3!(C.north east)$);
    \coordinate (Cright) at
      ($(C.north west)!2/3!(C.north east)$);

    \draw[transformation]
      (D.south)
      --
      node[pos=0.55,above,sloped] {$N$}
      (Cleft);

    \draw[transformation]
      (E.south)
      --
      node[pos=0.6,sloped,above] {$\tfrac{1}{\#\Omega}R$}
      (Cright);
  \end{tikzpicture}
  \caption{Transformations of the inner distribution.}\label{fig:delsarte_three_bases}
\end{figure}
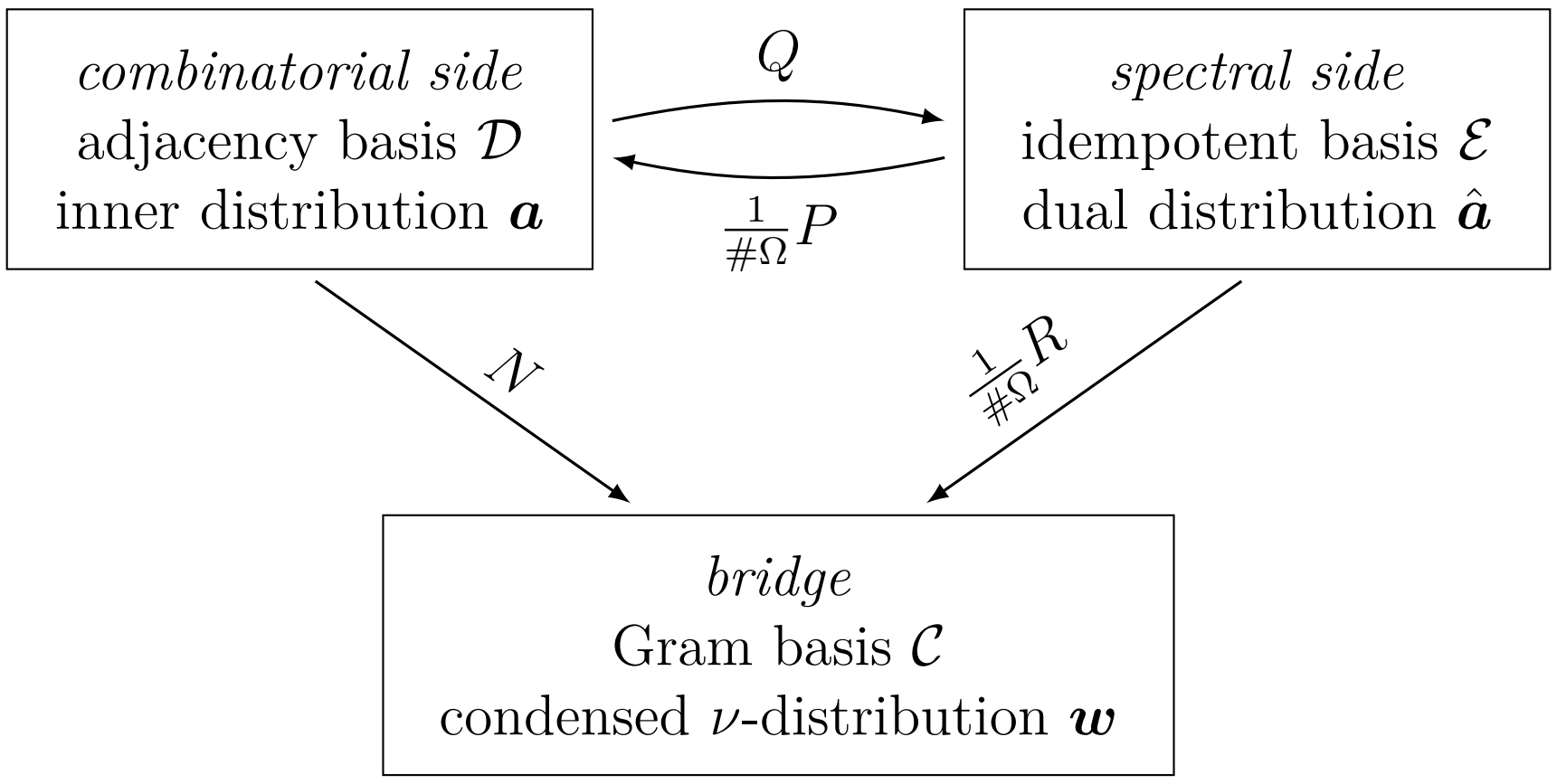

Similarly, by Equations~\eqref{eq:C_to_D} and~\eqref{eq:C_to_E}, the matrices $N$ and $R$ encode the expansions of the Gram basis $\mathcal C$ in the bases $\mathcal D$ and $\mathcal E$, respectively.
At the level of distributions, $N$ transforms from the $\mathcal D$-side to the $\mathcal C$-side, while $\frac{1}{\#\Omega}R$ transforms from the $\mathcal E$-side to the $\mathcal C$-side.
The full distribution-level setting is depicted in Figure~\ref{fig:delsarte_three_bases}.
Comparing the two transformations from the $\mathcal D$-side to the
$\mathcal C$-side yields the identity
\begin{equation}\label{eq:N_eq_RQ}
	N=\frac{1}{\#\Omega}RQ\text{,}
\end{equation}
which we record for later use.

\begin{definition}
As a natural generalization of Delsarte's theory for real-valued functions \cite{Delsarte-1977-PhilRR32[5-6]:373-411} to complex values, for $\beta\in\C^{\Omega}\setminus\{\vek{0}\}$, we define
\begin{enumerate}[(i)]
	\item the \emph{inner distribution} $\vek{a} = (a_0,\ldots,a_n)$ of $\beta$, where%
	\footnote{
		We are following Delsarte's established definition of the inner distribution, where the scaling factor ${\norm{\beta}^{-2}}$ is chosen such that $a_0 = 1$.
		However, this forces us to exclude the zero function $\beta = \vek{0}$.
		Omitting that factor in the definition, all the following results work in an analogous way, for all functions $\beta : \Omega \to \C$ including the zero function.
	}
	\[
		a_i
		= \frac{1}{\norm{\beta}^2}\sum_{\substack{x,y \in \Omega \\ h(x \wedge y) = e_i}} \overline{\beta(x)} \beta(y)
		= \frac{\beta^{\ast} D_i \beta}{\norm{\beta}^2}
		= \bar{\alpha}_{e_i}\text{.}
	\]
	Clearly, $a_i \in \R$,
	\[
		a_0 = 1
		\qquad\text{and}\qquad
		a_0 + \ldots + a_n = \frac{\abs{\#\beta}^2}{\norm{\beta}^2}\text{.}
	\]

	\item the \emph{dual (inner) distribution} of $\beta$ as
	\[
		\hat{\vek{a}} = (\hat{a}_0,\ldots,\hat{a}_n) = Q\vek{a}\text{.}
	\]
	We have
	\[
		\hat{a}_0 = \frac{\abs{\#\beta}^2}{\norm{\beta}^2}
		\qquad\text{and}\qquad
		\hat{a}_0 + \ldots + \hat{a}_n = \#\Omega\text{.}
	\]
\end{enumerate}
\end{definition}

For a nonzero function $\beta\colon\Omega\to\C$, the inner distribution $\vek a=(a_0,\ldots,a_n)$ is simply the condensed averaged intersection distribution, encoding the combinatorial data on the $\mathcal D$-side.
The corresponding encoding on the $\mathcal E$-side is given by the dual distribution $\hat{\vek a}=Q\vek a$ and is available only for Delsarte-regular $\wedge$-semilattices.
We now determine the corresponding representation on the intermediate Gram side.

In view of Equation~\eqref{eq:C_to_D}, we define the \emph{$\nu$-distribution} $\vek\omega=(\omega_0,\ldots,\omega_m)$ of $\beta$ by
\[
	\omega_r = \sum_{i=0}^n \nu(r,e_i)\,a_i = \sum_{s=0}^m \nu(r,s) \bar{\alpha}_s \text{.}
\]
Thus, $\vek{\omega}$ is the $\nu$-transform of the averaged intersection distribution.
Note that this formula defines the $\nu$-distribution for an arbitrary finite regular $\wedge$-semilattice.
Since $\nu(0,e_i)=1$ for every $i$, we have the boundary value
\[
	\omega_0 = \sum_{i=0}^n a_i = \frac{\abs{\#\beta}^2}{\norm{\beta}^2}\text{.}
\]

The representation of the inner distribution corresponding to the Gram basis is obtained by restricting $\vek\omega$ to the indices $p_0,\ldots,p_n$.
We call the resulting vector
\[
	\vek{w} = N\vek{a} = (\omega_{p_0},\ldots,\omega_{p_n})
\]
the \emph{condensed $\nu$-distribution} of $\beta$.
No information is lost in this condensation:

\begin{lemma}\label{lem:recover_nu_distribution}
	For all $r\in\{0,\ldots,m\}$,
	\[
		\omega_r = (\nu(r,e_0),\,\ldots,\,\nu(r,e_n)\bigr) N^{-1}\vek w\text{.}
	\]
	In particular, the condensed $\nu$-distribution uniquely determines the full $\nu$-distribution.
\end{lemma}

\begin{proof}
	Since $\vek{w} = N\vek{a}$,
	\[
		(\nu(r,e_0),\,\ldots,\,\nu(r,e_n)\bigr) N^{-1}\vek w
		= (\nu(r,e_0),\,\ldots,\,\nu(r,e_n)\bigr) \vek{a}
		= \sum_{i=0}^n \nu(r,e_i) a_i
		= \omega_r\text{.}
	\]
\end{proof}

Because $\mathcal{C}$ bridges $\mathcal{D}$ and $\mathcal{E}$, we may expect the $\nu$-distribution to exhibit both combinatorial and spectral aspects.
The following results illustrate both aspects.

\paragraph{Combinatorial perspective on the $\nu$-distribution}
As noted above, the inner distribution coincides with the condensed averaged intersection distribution.
Consequently, the combinatorial results of Section~\ref{sec:design_characterization} admit a formulation in terms of the $\nu$-distribution.
In particular, Theorem~\ref{thm:general:design_characterize_mendelsohn} can be reformulated as follows.

\begin{theorem}\label{thm:nu_dist_eq_ineq}
	Let $(X,{\leq})$ be a finite regular $\wedge$-semilattice, let $\beta\in\C^{\Omega}\setminus\{\vek{0}\}$, and let $(\omega_0,\ldots,\omega_m)$ be the $\nu$-distribution of $\beta$.
	Then for all $r\in\{0,\ldots,m\}$, the $r$-th coefficient of the $\nu$-distribution satisfies
	\begin{equation}\label{eq:nu_dist_eq_ineq}
		\omega_r \geq \nu(r,m) \frac{\theta(r)}{\theta(0)} \, \frac{\abs{\#\beta}^2}{\norm{\beta}^2}\text{.}
	\end{equation}
	Moreover, $\beta$ is a $t$-design if and only if equality holds for $r=t$.%
	\footnote{
		By Corollary~\ref{cor:general:mendelsohn_design}, equivalently, equality holds for all $r\in\{0,\ldots,t\}$.
	}
\end{theorem}

\paragraph{Spectral perspective on the $\nu$-distribution}

Theorem~\ref{thm:nu_dist_eq_ineq} parallels the following key property of the dual distribution.

\begin{fact}[{{\cite[Th.~3.3]{Delsarte-1973-PhilRRSuppl10}}}]\label{fact:dual_dist_eq_ineq}
	Let $\mathcal{R}$ be an $n$-class association scheme, let $\beta\in\C^{\Omega}\setminus\{\vek{0}\}$, and let $\hat{\vek{a}} = (\hat{a}_0,\ldots,\hat{a}_n)$ be the dual distribution of $\beta$.
	Then for all $k\in\{0,\ldots,n\}$,
	\begin{equation}\label{eq:dual_dist_eq_ineq}
		\hat{a}_k \geq \delta_{k0}\frac{\abs{\#\beta}^2}{\norm{\beta}^2}\text{.}
	\end{equation}
	Moreover, $\beta$ is a Delsarte $t$-design if and only if equality holds for all $k\in\{0,\ldots,t\}$.%
	\footnote{
		These conditions are $\hat{a}_0 = \frac{\abs{\#\beta}^2}{\norm{\beta}^2}$, which is always true, and the vanishing conditions $\hat{a}_k = 0$ for all $k\in \{1,\ldots,t\}$.
	}
\end{fact}

\begin{remark}
	For applications to poset $t$-designs in regular $\wedge$-semilattices, Theorem~\ref{thm:nu_dist_eq_ineq} has two conceptual advantages over Fact~\ref{fact:dual_dist_eq_ineq}.
	First, it applies in a less restrictive setting: no association scheme is needed, and hence regularity property~\ref{regular:pi} is not required.
	Second, it characterizes $t$-designs by a single equality among the entries of the $\nu$-distribution, whereas their characterization through the dual distribution involves $t'$ vanishing conditions, with $t'$ as in Fact~\ref{fct:poset_des_vs_delsarte_des} and, in particular, $t' = t$ in the short case.
\end{remark}

\section{Comparison with Delsarte's LP bound}\label{sec:compare}

Fact~\ref{fact:dual_dist_eq_ineq} underlies Delsarte’s LP bound for $t$-designs, just like Theorem~\ref{thm:general:design_characterize_mendelsohn} underlies the combinatorial LP bound in Theorem~\ref{thm:general:LP_design}.
Specifically:

\begin{fact}[Delsarte's LP bound for $t$-designs]\label{fct:general:delsarte_lp_design}
	Let $\mathcal{R}$ be an $n$-class association scheme on a set $\Omega$ and let $D\subseteq\Omega$ be a nonempty Delsarte $t$-design.
	Then its inner distribution $(a_0,\ldots,a_n)$ is a feasible solution of the linear program
	\begin{align*}
		\sum_{i=0}^n Q_k(i)\,x_i & = 0 & &\text{for all $k\in\{1,\ldots,t\}$,} \\
		x_0 & = 1\text{,} \\
		x_i & \ge 0 & &\text{for all $i\in\{0,\ldots,n\}$,} \\
		\sum_{i=0}^n Q_k(i)\,x_i & \ge 0 & &\text{for all $k\in\{t+1,\ldots,n\}$}
	\end{align*}
	in the variables
	\[
		\vek{x} = (x_0,\ldots,x_n)\in\R^{n+1}
	\]
	with objective function
	\[
		\text{minimize}\quad \vek{x}\longmapsto x_0 + \ldots + x_n\text{.}
	\]
	Moreover, $\#D$ is at least the optimal value of this linear program.
\end{fact}

For poset $t$-designs in Delsarte-regular semilattices, both Delsarte's classical LP bound from Fact~\ref{fct:general:delsarte_lp_design} and the new combinatorial LP bound from Theorem~\ref{thm:general:LP_design} are available.
Delsarte's bound is applied to $t'$-designs, with $t'$ as defined in Fact~\ref{fct:poset_des_vs_delsarte_des}; in particular, $t' = t$ in the short case.
To compare these bounds, we relate the linear conditions on the $\nu$-distribution from Theorem~\ref{thm:nu_dist_eq_ineq} to the corresponding conditions on the dual distribution from Fact~\ref{fact:dual_dist_eq_ineq}.
As is customary, we treat the equalities and inequalities abstractly: we allow an arbitrary vector $\vek{a}\in\C^{n+1}$ in place of an inner distribution, without requiring that $\vek{a}$ be induced by some $\beta\in\C^\Omega$.
Similarly, we replace the quantity $\frac{\abs{\#\beta}^2}{\norm{\beta}^2} = a_0 + \ldots + a_n$ by an independent parameter $b\in\C$.
For statements involving inequalities, we restrict $\vek{a}$ and $b$ to real values.

\begin{lemma}\label{lem:C_row_column_sum}
	Let $r,s\in\{0,\ldots,m\}$ with $r\leq s$.
	The symmetric matrix $W_{rs}^{\ast} W_{rs}$ has constant row sum and constant column sum, which both equal $\theta(r,s) \nu(r,s)$.
\end{lemma}

\begin{proof}
Using the row and column sums of $W_{rs}$ from Lemma~\ref{lem:W_row_column_sum}, we obtain
\[
	W_{rs}^{\ast} W_{rs} \vek{1}_{X_s}
	= \theta(r,s) W_{rs}^{\ast} \vek{1}_{X_r}
	= \theta(r,s) \nu(r,s) \vek{1}_{X_s}\text{.}
\]
Thus, $W_{rs}^{\ast}W_{rs}$ has constant row sum $\theta(r,s)\nu(r,s)$.
Since this matrix is symmetric, it has the same constant column sum.
\end{proof}

\begin{lemma}\label{lem:rho_bar}
	For all $r\in\{0,\ldots,m\}$ and $k,\ell\in\{0,\ldots,n\}$, the numbers $\bar{\rho}$ satisfy
	\begin{enumerate}[(a)]
		\item\label{lem:rho_bar:nu_P}
		$\displaystyle\bar\rho(r,\ell) = \sum_{i=0}^n \nu(r,e_i) P_i(\ell)$\text{,}

		\item\label{lem:rho_bar:natural}
		$\bar\rho(r,\ell) \in\N$\text{,}%
		\footnote{
			In this article, $0\in\N$.
		}

		\item\label{lem:rho_bar:triangular}
		$\bar\rho(r,\ell)=0$ if $p_\ell>r$\text{,}
		
		\item\label{lem:rho_bar:boundary}
		$\bar\rho(r,0)=\theta(r)\nu(r,m) = \theta(r) \mu(0,r)$\text{,}

		\item\label{lem:rho_bar:rho}
		$\bar\rho(p_k,\ell)=\rho(k,\ell)$\text{.}
	\end{enumerate}
\end{lemma}

\begin{proof}
	Parts~\ref{lem:rho_bar:triangular}, \ref{lem:rho_bar:rho}, and the nonnegativity of $\bar{\rho}(r,\ell)$ follow from the discussion in Section~\ref{sec:distributions}.
	By Equation~\eqref{eq:C_to_D} and the definition of the eigenmatrix $P$,
	\[
		W^{\ast}_{rm} W_{rm}
		= \sum_{i=0}^n \nu(r,e_i) D_i
		= \sum_{i=0}^n \nu(r,e_i) \sum_{\ell=0}^n P_i(\ell) E_\ell
		= \sum_{\ell=0}^n \Big(\sum_{i=0}^n \nu(r,e_i) P_i(\ell)\Big) E_\ell\text{.}
	\]
	Comparing this to Equation~\eqref{eq:rho_bar_def} and using the uniqueness of basis expansions yields Part~\ref{lem:rho_bar:nu_P}.
	Moreover, since the numbers $P_i(\ell)$ and $\nu(r,e_i)$ are integers, so is $\bar\rho(r,\ell)$.
	Together with the nonnegativity, this proves Part~\ref{lem:rho_bar:natural}.

	Part~\ref{lem:rho_bar:boundary}:
	With the all-ones matrix $J = \#\Omega E_0$, we have
	\[
		\theta(r)\nu(r,m) J
		\overset{\text{Lem.~\ref{lem:C_row_column_sum}}}{=} \#\Omega\, W_{rm}^{\ast}W_{rm} E_0
		\overset{\text{Eq~\eqref{eq:rho_bar_def}}}{=} \#\Omega \sum_{\ell=0}^n \bar\rho(r,\ell) E_\ell E_0
		= \bar\rho(r,0) J\text{,}
	\]
	where we used the pairwise orthogonality of the basis matrices $E_\ell$ in the last step.
	Therefore, $\bar\rho(r,0) = \theta(r) \nu(r,m)$.
	The second equality follows from Equation~\eqref{eq:size_X_i}.
\end{proof}

We define the rectangular $(m+1) \times (n+1)$ matrices
\[
	\bar{N} = (\nu(r,e_i))_{r\in\{0,\ldots,m\}, i\in\{0,\ldots,n\}}
	\qquad\text{and}\qquad
	\bar R = (\bar\rho(r,\ell))_{r\in\{0,\ldots,m\},\ell\in\{0,\ldots,n\}}\text{.}
\]
Restricting $\bar{N}$ and $\bar{R}$ to the rows $p_0,\ldots,p_n$ recovers $N$ and $R$, respectively.
Furthermore, $\bar{N}$ is the restriction of $(\nu)$ to the columns $e_0,\ldots,e_n$.
We remark that the statement of Lemma~\ref{lem:recover_nu_distribution} can be written in matrix form as
\[
	\vek{\omega} = \bar{N} N^{-1} \vek{w}\text{.}
\]

\begin{lemma}\label{lem:barR=barNP}
We have
\[
	\bar{R} = \bar{N} P
	\qquad\text{and}\qquad
	\bar{N} = \frac{1}{\#\Omega} \bar{R} Q\text{.}
\]
\end{lemma}

\begin{proof}
	The first identity is the matrix form of Lemma~\ref{lem:rho_bar}\ref{lem:rho_bar:nu_P}, and the second follows from it using $P^{-1} = \frac{1}{\#\Omega} Q$.
\end{proof}

\begin{theorem}\label{thm:gram_vs_dual}
	Let $\tau\in\{0,\ldots,m\}$, and put $\kappa = \max\{k\in\{0,\ldots,n\}\mid p_k\leq \tau\}$.
	\begin{enumerate}[(a)]
		\item\label{thm:gram_vs_dual:eq}
		For all $\vek{a}\in\C^{n+1}$ and $b \in \C$,
		\[
			\!\!\!\!\forall \ell\in\{0,\ldots,\kappa\} : (Q \vek{a})_\ell = \delta_{\ell0} b
			\;\iff\;
			\forall r\in\{0,\ldots,\tau\} : (\bar{N} \vek{a})_r = \nu(r,m) \frac{\theta(r)}{\theta(0)} b\text{.}
		\]
		\item\label{thm:gram_vs_dual:ineq}
		For all $\vek{a}\in\R^{n+1}$ and $b \in \R$,
		\[
			\!\!\!\!\forall \ell\in\{0,\ldots,\kappa\} : (Q \vek{a})_\ell \geq \delta_{\ell0} b
			\;\implies\;
			\forall r\in\{0,\ldots,\tau\} : (\bar{N} \vek{a})_r \geq \nu(r,m) \frac{\theta(r)}{\theta(0)} b\text{.}
		\]
	\end{enumerate}
\end{theorem}

\begin{proof}
	For a nonnegative integer $a$, let $\bar{a} = \{0,\ldots,a\}$.
	For a matrix $A$, we denote its restriction to a set $X$ of row indices and a set $Y$ of column indices by $A|_{X \times Y}$.

	With $\vek{e} = (1,0,\ldots,0)^\top\in \Q^{\kappa + 1}$, the statement of Part~\ref{thm:gram_vs_dual:eq} can be written in matrix form as
	\begin{equation}\label{eq:gram_vs_dual_matrix_form}
		Q|_{\bar{\kappa} \times \bar{n}} \vek{a} = b \vek{e}
		\iff
		\bar{N}|_{\bar{\tau} \times \bar{n}} \vek{a} = \frac{b}{\#\Omega} \bar{R}|_{\bar{\tau} \times \bar\kappa}\vek{e}\text{,}
	\end{equation}
	where the right-hand side of the second equation is obtained from Lemma~\ref{lem:rho_bar}\ref{lem:rho_bar:boundary} as $\nu(r,m) \frac{\theta(r)}{\theta(0)} b = \frac{b}{\#\Omega} \bar\rho(r,0)$.
	Part~\ref{thm:gram_vs_dual:ineq} can be rewritten correspondingly.

	For Part~\ref{thm:gram_vs_dual:eq} \enquote{$\Rightarrow$}, we show that left multiplication by $\frac{1}{\#\Omega}\bar{R}|_{\bar\tau \times \bar\kappa}$ transforms the first equation in Equation~\eqref{eq:gram_vs_dual_matrix_form} into the second.
	For the right-hand sides, this is obvious.
	For the left-hand sides, Lemma~\ref{lem:barR=barNP} gives $\frac{1}{\#\Omega}\bar RQ = \bar N$.
	Restricting the rows to $\bar\tau$ is immediate, while the triangular form of $\bar R$ from Lemma~\ref{lem:rho_bar}\ref{lem:rho_bar:triangular} permits the column restriction to $\bar\kappa$.
	Hence,
	\[
		\frac{1}{\#\Omega}\bar R|_{\bar\tau\times \bar\kappa} Q|_{\bar\kappa \times \bar{n}} = \bar N|_{\bar\tau \times \bar{n}}\text{.}
	\]

	Part~\ref{thm:gram_vs_dual:ineq} follows from the same transformation, since all entries of the transformation matrix $\frac{1}{\#\Omega}\bar{R}|_{\bar\tau \times \bar\kappa}$ are nonnegative by Lemma~\ref{lem:rho_bar}\ref{lem:rho_bar:natural}.
	Hence, each component of $\bar{N}|_{\bar{\tau} \times \bar{n}}\vek{a}$ is a nonnegative linear combination of the components of $Q|_{\bar{\kappa} \times \bar{n}} \vek{a}$, so the transformation preserves componentwise inequalities.

	For Part~\ref{thm:gram_vs_dual:eq} \enquote{$\Leftarrow$}, suppose that the second equation in~\eqref{eq:gram_vs_dual_matrix_form} holds.
	Restricting this equation to the rows $p_0,\ldots,p_{\kappa}$ yields
	\[
		N|_{\bar\kappa\times\bar n}\vek a
		= \frac{b}{\#\Omega} R|_{\bar\kappa\times\bar\kappa}\vek e\text{.}
	\]
	As a principal submatrix of the invertible lower triangular matrix $R$, the matrix $R|_{\bar\kappa\times\bar\kappa}$ is also invertible.
	Left multiplication by $\#\Omega(R|_{\bar\kappa\times\bar\kappa})^{-1}$ therefore yields the first equation in~\eqref{eq:gram_vs_dual_matrix_form}.
	For the left-hand side, note that the identity $N = \frac{1}{\#\Omega}RQ$ from Equation~\eqref{eq:N_eq_RQ} restricts, by the lower triangular form of $R$, to
	\[
		N|_{\bar\kappa\times\bar n}
		=
		\frac{1}{\#\Omega}
		R|_{\bar\kappa\times\bar\kappa}
		Q|_{\bar\kappa\times\bar n}\text{.}
	\]
\end{proof}

\begin{remark}
	Many of the technicalities in the above proof disappear when one restricts to short semilattices.
	In this case, $\bar{N} = N$ and $\bar{R} = R$, so the extension $\bar\rho$ of the numbers $\rho$ is unnecessary.
	Moreover, $\kappa = \tau$, so the transformation matrix $\frac{1}{\#\Omega} R|_{\bar{\tau} \times \bar{\tau}}$ is square and invertible and therefore directly yields both directions of implication in Part~\ref{thm:gram_vs_dual:eq}.
\end{remark}

\begin{remark}
Our motivation for stating Theorem~\ref{thm:gram_vs_dual} is to compare the systems of equalities and inequalities from Fact~\ref{fact:dual_dist_eq_ineq} and Theorem~\ref{thm:nu_dist_eq_ineq}.
In this setting, $\vek{a}$ is the inner distribution of a function $\beta\in\C^{\Omega}\setminus\{\vek{0}\}$, $Q\vek{a}$ is its dual distribution, $\bar{N}\vek{a}$ is its $\nu$-distribution, and
\[
	b = \frac{\abs{\#\beta}^2}{\norm{\beta}^2} = a_0 + \ldots + a_n\text{.}
\]
In the set case, where $\beta = \chi_A$ is the characteristic function of a nonempty subset $A \subseteq \Omega$, we have $\#\beta = \norm{\beta}^2 = \#A$, and hence
\[
	a_0 + \ldots + a_n = \#A\text{.}
\]

In Delsarte's LP from Fact~\ref{fct:general:delsarte_lp_design}, Theorem~\ref{thm:gram_vs_dual}\ref{thm:gram_vs_dual:eq} allows us to replace the dual-distribution equations from Fact~\ref{fact:dual_dist_eq_ineq}---either all of them or an initial segment---by the corresponding $\nu$-distribution equations from Theorem~\ref{thm:nu_dist_eq_ineq}, without changing the feasible region and hence the optimal value.
Here, a cutoff $\tau$ on the Gram side corresponds to the cutoff $\kappa=\max\{k\mid p_k\leq\tau\}$ on the spectral side.
For the Johnson scheme, and presumably for other schemes as well, this mitigates, to some extent, the rapid growth in the magnitudes of the coefficients.
However, computational experiments in \cite{Holst-2025-masters_thesis} indicate that the impact on the LP solver, in terms of both running time and the range of solvable instances, is uneven.
In \cite{Chan-Wilson-2001}, equations derived from Equations~\eqref{eq:nu_dist_eq_ineq} and~\eqref{eq:dual_dist_eq_ineq} were combined to obtain lower bounds on the index $\lambda$ for certain parameter sets of combinatorial designs.
Theorem~\ref{thm:gram_vs_dual}\ref{thm:gram_vs_dual:eq} now reveals that, unfortunately, adding the $\nu$-transform equations~\eqref{eq:nu_dist_eq_ineq} to Delsarte's LP yields no additional constraints on the inner distribution.

The dual-distribution inequalities may likewise be replaced, up to any cutoff $\tau$, by the corresponding $\nu$-distribution inequalities using Theorem~\ref{thm:gram_vs_dual}\ref{thm:gram_vs_dual:ineq}.
In this case, however, the resulting linear program is generally only a relaxation and may therefore be weaker.
When all equations and inequalities are replaced, that is, when Part~\ref{thm:gram_vs_dual:eq} is applied with $\tau=t$ and Part~\ref{thm:gram_vs_dual:ineq} with $\tau=m$, Delsarte's LP bound from Fact~\ref{fct:general:delsarte_lp_design} is replaced by the combinatorial LP bound from Theorem~\ref{thm:general:LP_design}.%
\footnote{
	More precisely, we first add to each dual-distribution equality the corresponding redundant inequality.
	We then replace the resulting complete inequality system using Part~\ref{thm:gram_vs_dual:ineq} with $\tau=m$, and replace the equality system using Part~\ref{thm:gram_vs_dual:eq} with $\tau=t$.
	Finally, we remove the inequalities made redundant by the corresponding new equalities.
}
This yields the following conclusion.
\end{remark}

\begin{corollary}\label{cor:delsarte_lp_vs_new_lp}
	Let $(X,\leq)$ be a finite Delsarte-regular semilattice.
	Let $t\in\{0,\ldots,m\}$ and define $t'$ as in Fact~\ref{fct:poset_des_vs_delsarte_des}.
	Then every feasible solution of Delsarte's LP from Fact~\ref{fct:general:delsarte_lp_design} for Delsarte $t'$-designs is a feasible solution of the combinatorial LP from Theorem~\ref{thm:general:LP_design} for $t$-designs.
	Consequently, Delsarte's LP bound is at least as large as the combinatorial LP bound.
\end{corollary}

\begin{proof}
	Let $\vek a$ be a feasible solution of Delsarte's LP, and put $b=a_0+\ldots+a_n$.
	Apply Theorem~\ref{thm:gram_vs_dual}\ref{thm:gram_vs_dual:eq} with $\tau=t$ to the dual-distribution equalities and Theorem~\ref{thm:gram_vs_dual}\ref{thm:gram_vs_dual:ineq} with $\tau=m$ to the dual-distribution inequalities.
	This yields all equalities and inequalities of the combinatorial LP from Theorem~\ref{thm:general:LP_design}.
	The remaining conditions and the objective functions of the two linear programs coincide.
\end{proof}

\begin{remark}
In our computational experiments, the two LPs had the same optimal value in most cases, but Delsarte's LP produced a strictly stronger bound in some cases.
Below, we give examples in which Delsarte's LP improves the lower bound on the index $\lambda$ obtained from divisibility conditions and other elementary methods:
the generalized Fisher bound $\#D \geq \binom{v}{\lfloor t/2\rfloor}$ \cite{RayChaudhuri-Wilson-1975-OsakaJM12[3]:737-744} and passage to derived or residual designs in the Johnson scheme, and analogous methods, including the Rao bound \cite{Rao-1947-SupplJRoyStatistSoc9:128-139} for simple orthogonal arrays $\OA(N,k,q,t)$ in the Hamming scheme.
The three examples illustrate the range of possibilities:
In the first, the LP optima agree.
In the second, Delsarte's LP has the larger optimum, but both LPs yield the same bound after imposing the integrality conditions.
In the third, the combinatorial LP bound does not improve the elementary bounds, while Delsarte's LP yields a considerably stronger final bound.

We used the LP solver \verb+soplex+ \cite{soplex, Gleixner-Steffy-Wolter-2016-INFORMSJComput28[2]:449-464, Gleixner-Steffy-2020-MProg183[1-2]:525-554} to compute exact rational solutions of the LPs.
\end{remark}

\begin{example}
We consider nonempty simple $4$-$(24,12,\lambda)$ designs, i.\,e., simple $4$-designs in the Johnson scheme $J(24,12)$.
The reduced parameters are
\[
	\#D = \lambda_0=\frac{322}{15}\lambda,\qquad
	\lambda_1=\frac{161}{15}\lambda,\qquad
	\lambda_2=\frac{77}{15}\lambda,\qquad
	\lambda_3=\frac73\lambda\text{.}
\]
Hence, the divisibility conditions are equivalent to $15\mid\lambda$, and, in particular,
\[
	\lambda \geq 15\text{.}
\]
The generalized Fisher inequality evaluates to $\#D \geq \binom{24}{2} = 276$, resulting in the weaker bound $\lambda \geq \frac{2070}{161} \approx \num{12.86}$.

Both LP bounds have the optimum $\frac{\num{22540}}{67}$ with the unique optimal solution
\[
	\vek a = (1,\, 0,\, 0,\, 0,\, \tfrac{560}{67},\, \tfrac{\num{11648}}{67},\, 0,\, \tfrac{7360}{67},\, \tfrac{2905}{67},\, 0,\, 0,\, 0,\, 0 )\text{.}
\]
The associated $\nu$-distribution is
\begin{multline*}
	\vek w = ( \tfrac{\num{22540}}{67},\, \tfrac{\num{135240}}{67},\, \tfrac{\num{355740}}{67},\, \tfrac{\num{539000}}{67},\, \tfrac{\num{519750}}{67},\\
	\tfrac{\num{336392}}{67},\, \tfrac{\num{159124}}{67},\, \tfrac{\num{69192}}{67},\, \tfrac{\num{33725}}{67},\, 220,\, 66,\, 12,\, 1 )\text{,}
\end{multline*}
and the associated dual distribution is
\begin{multline*}
	\hat{\vek a} = ( \tfrac{\num{22540}}{67},\, 0,\, 0,\, 0,\, 0,\, \tfrac{\num{1456084}}{33},\, \tfrac{\num{8824088}}{67},\, \num{178296}, \\
	\tfrac{\num{20349342}}{67},\, \tfrac{\num{6760390}}{11},\, \tfrac{\num{50992656}}{67},\, \tfrac{\num{1545232}}{3},\, \tfrac{\num{10400600}}{67} )\text{.}
\end{multline*}

Hence, the common LP optimum gives
\[
	\lambda \geq \tfrac{15}{322}\cdot \tfrac{\num{22540}}{67}
	= \tfrac{1050}{67} \approx \num{15.67}
	> 15\text{.}
\]
Together with the divisibility condition $15\mid\lambda$, this yields
\[
	\lambda\geq 30\text{.}
\]
Consequently, there is no simple $4$-$(24,12,15)$ design.
The existence of simple $4$-$(24,12,30)$ designs appears to be open.
\end{example}

\begin{example}
We consider nonempty simple binary orthogonal arrays $\OA(N,7,2,4)$, i.\,e., simple $4$-designs in the binary Hamming scheme $H(7,2)$.
We have $N=\#D=16\lambda$.
The Rao bound gives $N\geq 1+7+\binom{7}{2} = 29$.
Together with $16\mid N$, this yields only $N \geq 32$ and
\[
	\lambda\geq2\text{.}
\]
Note that, for orthogonal arrays, the divisibility condition on the index $\lambda$ is always trivial.

The combinatorial LP has optimum $36$ with the unique optimal solution
\[
	\vek a = ( 1,\, 0,\, \tfrac{21}{4},\, \tfrac{35}{2},\, 0,\, \tfrac{21}{2},\, \tfrac74,\, 0 )\text{.}
\]
The associated $\nu$-distribution is
\[
	\vek w = ( 36,\, 126,\, 189,\, \tfrac{315}{2},\, \tfrac{315}{4},\, \tfrac{105}{4},\, 7,\, 1 )
\]
and the associated dual distribution is
\[
\hat{\vek a} = (36,\,0,\,0,\,0,\,0,\,84,\,28,\,-20)\text{.}
\]
The negative final entry shows that this solution is not feasible for Delsarte's LP.

Indeed, Delsarte's LP has the larger optimum $\tfrac{128}{3} \approx \num{42.66}$ with the unique optimal solution
\[
	\vek a = ( 1,\, 0,\, 9,\, \tfrac{40}{3},\, \tfrac{25}{3},\, 8,\, 3,\, 0 )\text{.}
\]
The associated dual distribution is
\[
	\hat{\vek a} = ( \tfrac{128}{3},\, 0,\, 0,\, 0,\, 0,\, 64,\, \tfrac{64}{3},\, 0 )\text{,}
\]
and the associated $\nu$-distribution is
\[
	\vek w = ( \tfrac{128}{3},\, \tfrac{448}{3},\, 224,\, \tfrac{560}{3},\, \tfrac{280}{3},\, 30,\, 7,\, 1 )\text{.}
\]

Even though the two raw LP optima differ, after imposing $N=16\lambda$, they both yield $N \geq 48$ and hence
\[
	\lambda \geq 3\text{.}
\]
This strictly improves the elementary conclusion $\lambda\geq 2$ obtained from the Rao bound.

We remark that $\lambda = 3$ is not realizable either \cite[Prop.~3.3]{Seiden-Zemach-1966-AnnMathStatistics37[5]:1355-1370}, whereas $\lambda = 4$ is realized by the binary parity check code of length $7$, which even forms a simple $\OA(64,7,2,6)$ of strength $6$.
\end{example}

\begin{example}
	We consider nonempty simple $6$-$(19,9,\lambda)$ designs, i.\,e., simple $6$-designs in the ordinary Johnson scheme $J(19,9)$.
	We have $\#D = \lambda \binom{19}{6} / \binom{9}{6} = 323 \lambda$.
	The divisibility conditions yield $2 \mid \lambda$ and, in particular,
	\[
		\lambda \geq 2\text{.}
	\]
	The generalized Fisher inequality gives $\#D \geq \binom{19}{3} = 969$ and, consequently, $\lambda \geq \frac{969}{323} = 3$.
	Together with $2\mid \lambda$, we get the improvement
	\[
		\lambda \geq 4\text{.}
	\]

	The combinatorial LP has the optimum $\frac{2261}{2} = \num{1130.5}$ with the unique optimal solution
	\[
		\vek{a} = (1,\, 0,\, 0,\, 210,\, \tfrac{315}{2},\, 567,\, 105,\, 90,\, 0,\, 0)\text{.}
	\]
	Hence, $\#D \geq \frac{2261}{2}$ or $\lambda \geq \frac{2261/2}{323} = \frac{7}{2} = \num{3.5}$.
	Together with $2\mid \lambda$, this again yields the final elementary bound
	\[
		\lambda \geq 4\text{.}
	\]
	The associated $\nu$-distribution is
	\[
		\vek{w} = (\tfrac{2261}{2},\, \tfrac{9639}{2},\, 8568,\, 8232,\, \tfrac{9261}{2},\, \tfrac{3087}{2},\, 294,\, 36,\, 9,\, 1)\text{,}
	\]
	and the associated dual distribution is
	\[
		\hat{\vek{a}} = (\tfrac{2261}{2},\, 0,\, 0,\, 0,\, 0,\, 0,\, 0,\, \num{63954},\, \tfrac{\num{138567}}{2},\, -\num{41990})\text{.}
	\]
	The negative final entry shows that this solution is not feasible for Delsarte's LP.

	Indeed, Delsarte's LP turns out to have the larger optimum $3553$ with the unique optimal solution
	\[
		\vek{a} = (1,\, 0,\, 60,\, 420,\, 945,\, 1302,\, 630,\, 180,\, 15,\, 0)\text{.}
	\]
	The associated $\nu$-distribution is
	\[
		\vek w = (3553,\,\num{15147},\,\num{26928},\,\num{25872},\,\num{14553},\,4851,\,924,\,96,\,9,\,1)
	\]
	and the associated dual distribution is
	\[
		\hat{\vek{a}} = (3553,\, 0,\, 0,\, 0,\, 0,\, 0,\, 0,\, \num{42636},\, \num{46189},\, 0)\text{.}
	\]
	The resulting bound is $\lambda \geq \frac{3553}{323} = 11$, which, combined with the divisibility condition, improves further to
	\[
		\lambda \geq 12\text{.}
	\]
	The existence of a $6$-$(19,9,12)$ design is open.

	We remark that even the reduced parameters $5$-$(19,9,7)$ of a hypothetical $6$-$(19,9,2)$ design are not realizable.
	This was proved in~\cite{Harnau-1988-RostMKoll34:47-52} by a related method.
	The proof analyzes the solutions to the intersection equations and thus uses finer information than the averaged intersection numbers considered here.
\end{example}

\begin{remark}
	In conclusion, the two LP bounds have different advantages.
	Whenever Delsarte's LP is available, its bound is at least as strong as the combinatorial LP bound.
	The combinatorial LP bound nevertheless produces non-elementary bounds.
	It has a transparent combinatorial interpretation, and applies to the broader class of regular semilattices without requiring an association scheme.
	Its coefficients are also typically easier to compute, making it a practical substitute when Delsarte's LP is unavailable or the eigenvalues of the associated scheme are unknown or difficult to determine.
\end{remark}

\section*{Acknowledgments}

The main ideas and mathematical results of this work were developed without the use of AI during a research visit by the second author to the University of Bayreuth in March 2026.
He gratefully acknowledges funding for this visit by the Deutsche Forschungsgemeinschaft (DFG, German Research Foundation) -- Project-ID 491392403 -- TRR 358.

During the final preparation of the manuscript, the AI tool \emph{Microsoft Copilot Chat (Basic)} was used for proofreading, assistance with language, and the creation of examples.

\printbibliography
\end{document}